\documentclass[hidelinks,onefignum,onetabnum]{siamart251216}

\usepackage[utf8]{inputenc} 
\usepackage[T1]{fontenc}    
\usepackage{amsfonts}
\usepackage{graphicx}
\usepackage{epstopdf}
\usepackage{xcolor}
\usepackage{algorithmic}
\usepackage{amssymb}
\ifpdf
  \DeclareGraphicsExtensions{.eps,.pdf,.png,.jpg}
\else
  \DeclareGraphicsExtensions{.eps}
\fi

\newsiamremark{remark}{Remark}
\newsiamremark{hypothesis}{Hypothesis}
\crefname{hypothesis}{Hypothesis}{Hypotheses}
\newsiamthm{claim}{Claim}
\newsiamremark{fact}{Fact}
\crefname{fact}{Fact}{Facts}

\headers{Dispersion study for
2D RSWE in sphere.}{A. González, M.J. Castro and J. Macías}

\title{Dispersion analysis of linearly well-balanced finite-volume schemes for
the 2D rotating shallow water equations on the sphere.\thanks{\funding{This work has received funding from the European High Performance Computing Joint Undertaking (JU) and Spain, Italy, Iceland, Germany, Norway, France, Finland and Croatia [grant agreement No 101093038, ChEESE-2P]; the project PCI2022-134989-2 funded by MCIN/AEI/10.13039/501100011033; also by the European Union NextGenerationEU/PRTR; the DT-GEO project [HORIZON-INFRA-2021-TECH-01-01, number 101058129]; the projects PID2022-137637NB-C21, PCI2024-155061-2 and PID2025-170651NB-C21 funded by MCIN/AEI/10.13039/501100011033/ and ERDF A way of making Europe, and also by
the Grant PPRO-FQM216-G-2023 funded by Consejería de Universidad, Investigación
e Innovación and by ERDF Andalusia Program 2021-2027.
Manuel J.
Castro and Jorge Mac\'ias thank IMUS-Maria de Maeztu grant CEX2024-001517-M - Apoyo a Unidades de
Excelencia María de Maeztu for supporting this research, }}}

\author{A. González \thanks{Departamento de Análisis Matemático, Estadística e Investigación Operativa y Matemática Aplicada,
Facultad de Ciencias, Universidad de Málaga, Campus de Teatinos, 29010 Málaga, Spain  (\email{alexgp@uma.es}, \email{mjcastro@uma.es}, \email{jmacias@uma.es}).} \and M.J. Castro \footnotemark[2] \and J. Macías \footnotemark[2]}

\usepackage{amsopn}

\ifpdf
\hypersetup{
  pdftitle={Dispersion analysis of linearly well-balanced finite-volume schemes for the 2D rotating shallow water equations on the sphere.},
  pdfauthor={A. González, M. J. Castro, J. Macías}
}
\fi

\begin{document}

\maketitle

\begin{abstract}
Large-scale geophysical flows are primarily governed by geostrophic equilibrium, a balance between the Coriolis force and the pressure gradient. This balance underpins the geostrophic model, which provides an effective description of large-scale atmospheric and oceanic dynamics. This work extends a previous study \cite{GonzalezPino2026}, in which second- and third-order asymptotically well-balanced finite-volume schemes were developed for the two-dimensional rotating nonlinear shallow water equations in spherical coordinates. These schemes are designed to preserve high-order approximations of geostrophic equilibrium in the low-Rossby-number limit. Here, we investigate the linear dispersion properties of the second-order schemes and introduce a new first-order scheme that was not considered in the previous study. Numerical experiments assess the dispersive behavior of the schemes and highlight the importance of preserving at least a polynomial representation of geostrophic equilibrium to ensure accurate long-term simulations. Finally, we apply the proposed schemes to the simulation of a real meteotsunami event, using atmospheric forcing data and realistic topobathymetry.

\end{abstract}



\section{Introduction} \label{sec:intro}

The nonlinear shallow water equations (NLSWE) constitute a depth-averaged model for shallow, homogeneous, incompressible, and inviscid flows and have been extensively used in environmental and geophysical applications, where they have demonstrated high predictive accuracy~\cite{Zeitlin2018, GarciaNavarro2019}. Despite being formulated as a two-dimensional system, the NLSWE retains essential dynamical features of the underlying three-dimensional flow, including nonlinear advection and wave–vortex interactions. 
In the context of large-scale geophysical flows, two fundamental features must be accounted for: (i) a spherical coordinate formulation, as the geometric effects associated with Earth's curvature cannot be neglected; and (ii) a rotating reference frame, since Coriolis forces arising from Earth's rotation play a key role in governing the flow dynamics.
A standard model that consistently accounts for these effects is the two-dimensional rotating nonlinear shallow water equations (RNLSWE) with variable bottom topography~(\ref{TwoDimRotatingSWE}) (see~\cite{Pedlosky1987}, pp.~59–63, for a rigorous derivation):
%
%
\begin{equation} \label{TwoDimRotatingSWE}
\begin{cases}
    \partial_{t} h+\nabla \cdot (h\vec{u})=0, \\
    \partial_{t} \vec{u}+\vec{u}\cdot \nabla \vec{u}+\frac{1}{\mathrm{Fr}^2}\nabla h + \frac{1}{\mathrm{Ro}}2e_{z}\times \vec{u}=\frac{1}{\mathrm{Fr}^2}\nabla B, 
\end{cases}
\end{equation}
\noindent where $h$ denotes the total water depth; $\vec{u}$ is the depth-averaged velocity vector, $e_z$ is the vertical unit vector, and $B$ represents the bottom topography measured relative to a fixed reference level.
Furthermore, $\mathrm{Fr}=\frac{U}{\sqrt{gH}}$ and $\mathrm{Ro}=\frac{U}{fL}$ denote the Froude and Rossby numbers, respectively, where $g$ is the gravitational acceleration, $f$ is the Coriolis parameter, and $U$, $H$, and $L$ are characteristic velocity, depth, and length scales, respectively.

This system of PDEs can represent two types of wave motion that play an important role in basin-scale adjustment processes: inertia–gravity (Poincaré) waves and planetary (Rossby) waves~\cite{Pedlosky1987}. It is worth noting that the above formulation is valid only for smooth solutions. In the presence of discontinuities, such as shocks that may develop in finite time, a conservative formulation is required. Accordingly, in this work we adopt the conservative form of system~(\ref{TwoDimRotatingSWE}) in spherical coordinates.

When modeling long-lasting, large-scale geophysical flows, special attention must be given to the so-called geostrophic equilibrium, a steady state in which the Coriolis force balances the pressure gradient.  
The large-scale motions of the ocean and atmosphere are often close to geostrophic equilibrium. When this balance is disturbed, the flow undergoes a process known as \textit{geostrophic adjustment}, through which it evolves towards a new, nearly geostrophic state.
In this process, the initial adjustment occurs quickly through the emission of inertia-gravity waves. A subsequent, much slower adjustment takes place through the propagation of planetary waves which arise due to the variation of the Coriolis parameter with latitude. The nearly geostrophic state typically arises when both the Froude and Rossby numbers are small and of the same order, $\mathrm{Fr}\approx \mathrm{Ro}\approx 10^{-2}$ (see~\cite{Audusse2011} for details).

In Cartesian coordinates, the geostrophic equilibrium for the RNLSWE can be written as:
\begin{equation} \label{cartesian_geostrophic}
\begin{cases}
    g \, \partial_{x} (h-B) = fv, \\
    g \, \partial_{y} (h-B) = -fu,
\end{cases}
\end{equation}
where $(u,v)$ is the horizontal velocity field. The geostrophic equilibrium model~(\ref{cartesian_geostrophic}) provides valuable insight into atmospheric and oceanic dynamics, but it has certain limitations: it describes a stationary regime that relies heavily on the Rossby number being close to zero ($\mathrm{Ro} \ll 1$). However, this condition cannot be expected to hold throughout the evolution of a geophysical flow. One way to improve such models is by considering small perturbations around the steady state, incorporating a time-dependent nonlinear advective term scaled by the Rossby number. This leads to the quasi-geostrophic model (for a full derivation, see Chapter~4 of~\cite{Majda2012}). A key point regarding the 2D RNLSWE is that they can be interpreted as an approximation of the quasi-geostrophic model in regimes where both the Rossby and Froude numbers are small~\cite{Majda2012}. In these regimes, geostrophic balance plays a critical role. Consequently, numerical schemes designed to solve these equations often aim to preserve an exact or highly accurate representation of the geostrophic equilibrium~\cite{Arpaia2022,  Audusse2018, Audusse2021, Audusse2011, Bernard2009, Bonev2018, BOUCHUT2004, Castro2008, Castro2017, Chertock2017, Desveaux2021, Do2023, GonzalezTabernero2024, LukacovaMedvid’ova2007, NavasMontilla2018}. In other words, these schemes are \textit{well-balanced} or \textit{asymptotically well-balanced} for such stationary states. Well-balanced schemes for a specific steady state---or a set of steady states---enable the accurate resolution of small perturbations around the stationary solution, even on coarse meshes, since the steady state is captured up to machine precision (see~\cite{Arpaia2022, BOUCHUT2004, Castro2017, Castro2020, CastroDiaz2018, Chertock2017, Desveaux2021, Gallardo2008, GonzalezTabernero2024, GomezBueno2021, LukacovaMedvid’ova2007, NavasMontilla2018} and references therein).

The concept of geostrophic adjustment was first introduced by Rossby~\cite{Rossby1938} to describe the dynamical process by which an initially unbalanced flow evolves toward geostrophic equilibrium. This evolution gives rise to two distinct types of motion: high-frequency inertia–gravity waves (IGW) and low-frequency, slowly evolving quasi-geostrophic modes~\cite{ARAKAWA1977,Kuo1997,Kuo2000,Castro2008}. Starting from a general initial condition, the system relaxes toward a balanced state through the emission of fast IGW, whose energy propagates away from the adjustment region, leaving behind the quasi-geostrophic flow~\cite{ARAKAWA1977,Kuo1997,Kuo2000,BOUCHUT2004}. In the presence of sufficiently steep gradients in fluid depth or velocity, nonlinear effects may lead to shock formation during the emission of IGW. These shocks play a crucial role in the nonlinear geostrophic adjustment process, as they are associated with energy dissipation of up to 10\%~\cite{BOUCHUT2004}.

The RNLSWE constitute a minimal yet dynamically rich framework for modeling geostrophic adjustment, as they capture both the balanced flow and the dispersive wave dynamics induced by rotation. In particular, the RNLSWE admits dispersive wave solutions, in contrast to the standard NLSWE, for which the phase speed depends solely on the local state variables and is independent of the wavenumber. The inclusion of the Coriolis force introduces dispersion into the system, resulting in a phase velocity of the form $C(k)=\frac{\omega}{k}$, where $\omega$ is the angular frequency and $k$ is the wavenumber. Consequently, analyzing the dispersive properties of this system becomes a natural step. However, a detailed dispersive analysis of the full nonlinear system is analytically intractable.
For this reason, it is customary to consider the linearized system about a suitable steady state and to analyze the resulting (linear) dispersion relation. This linear framework enables a systematic assessment of the dispersive properties of numerical schemes and a direct comparison between their discrete dispersion relations and the exact continuous one~\cite{ARAKAWA1977,Castro2008}.

Regarding numerical schemes to simulate geostrophic adjustment and analyze the linear dispersion relation, some authors prefer to use the 1D RNLSWE as the simplest system that captures these features~\cite{Cahn1945, ARAKAWA1977, Kuo1997, Kuo2000, BOUCHUT2004}, while others employ the 2D RNLSWE~\cite{LeRoux2005, LeRoux2007, LeRoux2008}. Kuo et al.~\cite{Kuo1997} use finite-difference numerical methods to explore the formation of multiple bores during the transient nonlinear geostrophic adjustment process, as well as their decay due to rotational effects. In a subsequent publication~\cite{Kuo2000}, the same authors used a Lagrangian formulation to study how the initial imbalance in mass and/or momentum affects the final adjustment and to quantify the change in potential vorticity between the initial and final states. Bouchut et al.~\cite{BOUCHUT2004} propose high-resolution shock-capturing finite-volume numerical methods to investigate the nonlinear geostrophic adjustment of rectilinear fronts and jets in the one-dimensional rotating linear shallow water equations (1D RSWE). 
On the other hand, Arakawa and Lamb~\cite{ARAKAWA1977}, building on the work of Winninghoff~\cite{Winninghoff1968}, showed that the spatial staggering of dependent variables in a finite difference method for the 1D RSWE can lead to different discrete linear dispersion relations, resulting in varying simulations of geostrophic adjustment. A broad body of related work on the analysis of linear dispersion relations has since been developed within the finite element (FEM) framework~\cite{LeRoux2005, LeRoux2007, LeRoux2008, LeRoux2012, Melvin2013, Melvin2018, Staniforth2013}. 
Le Roux et al.~\cite{LeRoux2005} conducted a linear dispersion relation analysis for various finite element pairs in the 2D RSWE, aiming to identify efficient FEM that avoid spurious solutions in the representation of IGW. These spurious modes are small-scale numerical artifacts introduced by spatial discretization, which tend to become trapped on the computational grid, typically resulting in noisy solutions due to aliasing and energy accumulation at the smallest resolvable scales. Subsequent studies extended this work to a range of mixed-order interpolation finite element schemes~\cite{LeRoux2007}, applied the methodology to investigate the behavior of planetary Rossby waves~\cite{LeRoux2008}, and proposed a criterion to determine the existence and number of spurious inertial solutions~\cite{LeRoux2012}. Several works by Melvin~\cite{Melvin2013, Melvin2018} and Staniforth et al.~\cite{Staniforth2013} focus on developing new FE pairs that preserve and generalize key properties of the Arakawa C-grid to grids with various geometries, including rectangular, non-orthogonal quadrilateral, and triangular meshes.

The aforementioned studies are based on the Cartesian formulation of the RNLSWE. However, in the spherical framework, most research tends to overlook linear dispersion analysis, focusing instead on the development of advanced numerical schemes to simulate atmospheric and oceanic dynamics~\cite{Castro2017, Kent2023, Melvin2024}. Nonetheless, some studies have numerically investigated the phase speeds and corresponding eigenfunctions of linear waves extending from one pole to the other using spherical harmonic analysis~\cite{LonguetHiggins1968, Moura1976}. Others have used a novel formulation of the eigenvalue problem as a Schrödinger-like equation for zonally propagating waves in a spherical channel~\cite{DeLeon2009}, as well as an extended formulation covering the entire sphere for both baroclinic~\cite{DeLeon2011} and barotropic~\cite{Paldor2013} ocean models. Within this framework, the energy levels of the eigenvalue problem yield the dispersion relations of the zonally propagating waves, while the associated eigenfunctions determine the meridional structure of their amplitude.

In this work, we follow a similar approach to that of~\cite{ARAKAWA1977, Castro2008} to analyze the dispersive properties of semi-discrete numerical schemes (spatial discretization only), and fully explicit numerical schemes (both spatial and temporal discretizations), where different spatial reconstructions of the conserved variables result in distinct dispersion and amplification diagrams within the context of the 2D RSWE in spherical coordinates. Additionally, rather than delving into the theoretical framework of spherical harmonic analysis, we leverage the non-harmonic theory developed by Paldor, De-Leon, and Shamir~\cite{Paldor2006, DeLeon2009, DeLeon2011, Paldor2013, Shamir2016}, which offers an intermediate approach between planar harmonic waves and fully spherical harmonic waves, to study dispersive relations for Poincaré and Rossby modes over the entire sphere. The analysis shows that the linearly well-balanced geostrophic reconstructions introduced in this work barely modify the dispersive properties of the schemes, which are mainly determined by their order, both for the fast inertia-gravity waves and for the slow Rossby waves. Their benefit lies instead in a substantial reduction of the numerical damping of the slow, near-geostrophic motions, which are therefore preserved over much longer times.

The paper is organized as follows. Section~\ref{sec:2} introduces the nonlinear PDE system and derives its linearization around the state of water at rest under the assumption of a flat bottom. This linearized system constitutes the main focus of the present work.
Section~\ref{sec:3} describes the spatially semi-discrete numerical scheme, including its general formulation after approximating integrals using a quadrature rule and the Rusanov numerical flux.
Section~\ref{sec:4} addresses the geostrophic equilibrium and the well-balanced properties of the proposed scheme. The section begins by introducing the geostrophic balance in spherical coordinates as a steady-state solution of the linearized system. Then, the reconstruction procedure is presented, followed by the proposed first- and second-order local geostrophic reconstruction strategies. The section concludes with a theorem establishing the linear well-balanced property of the numerical method with respect to the geostrophic equilibrium.
Section~\ref{sec:5} is devoted to the analysis of linear dispersion. First, the exact linear dispersion relation of the system is derived by seeking planar harmonic wave solutions. Next, dispersion and amplification diagrams of the semi-discrete numerical schemes are presented and compared with the exact relations, and the numerical damping of the slow geostrophic mode is quantified.
Finally, several time discretization methods are applied to the semi-discrete schemes, and the dispersion and amplification properties of the resulting fully discrete schemes are analyzed and compared with the exact relations.
Section~\ref{sec:6} presents a set of numerical experiments designed to assess the dispersive and well-balanced properties of the proposed schemes in the simulation of Poincaré and Rossby modes arising from non-harmonic theory. Since these schemes are intended for meteotsunami modeling, the section concludes with a proof-of-concept simulation of a real meteotsunami that occurred in June 2014 in the Adriatic Sea, performed using the asymptotically well-balanced second-order scheme from \cite{GonzalezPino2026}. The paper concludes with a summary of the main findings and concluding remarks.

\section{PDE system} \label{sec:2}
The nonlinear shallow water system on the sphere, accounting for bottom topography, the Coriolis force, and spatiotemporal atmospheric source terms, can be expressed as a system of balance laws~\cite{Tort2014, Castro2017} of the form:
%
    %
    %
%
\begin{equation} \label{2DRotatingSWESphere}
\begin{cases}
$$\partial_{t}h_{\sigma}+\frac{1}{R}\bigg[\partial_{\theta}\bigg(\frac{Q_{\theta}}{\sigma}\bigg)+\partial_{\varphi}Q_{\varphi}\bigg]=0, \\

\partial_{t}Q_{\theta}+\frac{1}{R}\partial_{\theta}\bigg(\frac{Q_{\theta}^2}{h_{\sigma}\sigma}\bigg)+\frac{1}{R}\partial_{\varphi}\bigg(\frac{Q_{\theta}Q_{\varphi}}{h_{\sigma}}\bigg)+\frac{Q_{\theta}Q_{\varphi}}{Rh_{\sigma}\sigma}\partial_{\varphi}\sigma\\
\quad \quad \quad \quad \quad \quad \quad \quad +\frac{gh_{\sigma}}{R\sigma^2}\partial_{\theta}\eta_{\sigma}=fQ_{\varphi}-\frac{h_{\sigma}}{\rho R \sigma}\partial_{\theta}p^{a}, \\

\partial_{t}Q_{\varphi}+\frac{1}{R}\partial_{\theta}\bigg(\frac{Q_{\theta}Q_{\varphi}}{h_{\sigma}\sigma}\bigg)+\frac{1}{R}\partial_{\varphi}\bigg(\frac{Q_{\varphi}^2}{h_{\sigma}}\bigg)-\bigg(\frac{Q_{\theta}^2}{Rh_{\sigma}\sigma}+\frac{gh_{\sigma}\eta_{\sigma}}{R\sigma^2}\bigg)\partial_{\varphi}\sigma\\
\quad \quad \quad \quad \quad \quad \quad \quad +\frac{gh_{\sigma}}{R\sigma}\partial_{\varphi}\eta_{\sigma}=-fQ_{\theta}-\frac{h_{\sigma}}{\rho R}\partial_{\varphi}p^{a}, $$
\end{cases}
\end{equation}

\noindent where $R$ is the Earth's radius; $(\theta,\varphi)$ denote the longitude and latitude coordinates, respectively; $g$ is the gravitational acceleration; and $\sigma=\cos(\varphi)$.  The dependent variables are defined as follows: $h_{\sigma}=h\sigma$, where $h$ is the total water column thickness, including free surface fluctuations; $Q_{\theta}=q_{\theta}\sigma$, where $q_{\theta}$ is the mass flux in the longitudinal direction; $Q_{\varphi}=q_{\varphi}\sigma$, where $q_{\varphi}$ is the mass flux in the latitudinal direction; and $\eta_{\sigma}=\eta \sigma$, where $\eta = h - B$ is the free surface elevation. The source terms include $B$, the bottom topography measured from a reference level (usually the mean sea level); $p^{a}$, the time- and space-dependent atmospheric pressure; $f=2\,\Omega \sin \varphi$, the latitude-dependent Coriolis parameter; $\Omega$, the Earth's angular velocity; and $\rho$, the water density. Note that the spherical approach introduces additional terms multiplied by $\partial_{\varphi}\sigma$, which are intrinsically related to the curvature of the Earth.

In this work, the linear dispersion study is based on the system resulting from linearizing~(\ref{2DRotatingSWESphere}) around the state of water at rest, assuming a flat bottom and uniform atmospheric pressure. To achieve this, we set $\nabla p^{a}=0$ and $\nabla B=0$. We choose a background state where $H=\text{const.} > 0$, $u_{\theta}=0$, and $u_{\varphi}=0$. Specifically, the unknown variables are expressed as $h=H+\epsilon \, \widetilde{h}$, $u_{\theta}=0+\epsilon \, \widetilde{u_{\theta}}$, and $u_{\varphi}=0+\epsilon \, \widetilde{u_{\varphi}}$, where $\epsilon \ll 1$, indicating that $\widetilde{h}$, $\widetilde{u_{\theta}}$, and $\widetilde{u_{\varphi}}$ are small perturbations about the background state. 

Next, to retrieve the conserved variables of system~(\ref{2DRotatingSWESphere}), we first multiply $h$ by $\sigma$ to recover $h_{\sigma}= H_{\sigma}+\epsilon \, \widetilde{h_{\sigma}}$, and then multiply the velocities by $h_{\sigma}$ to obtain the mass fluxes $Q_{\theta}=\epsilon \, H_{\sigma} \widetilde{u_{\theta}}$ and $Q_{\varphi}=\epsilon \, H_{\sigma} \widetilde{u_{\varphi}}$, where terms of $\mathcal{O}(\epsilon^2)$ have been neglected. Substituting these expressions into system~(\ref{2DRotatingSWESphere}) and again neglecting $\mathcal{O}(\epsilon^2)$ terms yields the following linear system:
\begin{equation} \label{2DLinearRtotatingSWESphere}
\begin{cases}
    \partial_{t}(\epsilon \widetilde{h_{\sigma}})+\frac{H}{R}\big[\partial_{\theta}(\epsilon \widetilde{u_{\theta}})+\partial_{\varphi}(\sigma \epsilon \widetilde{u_{\varphi}})\big]=0, \\
    H_{\sigma}\partial_{t}(\epsilon \widetilde{u_{\theta}}) +\frac{gH_{\sigma}}{R\sigma}\partial_{\theta}(\epsilon \widetilde{h}) = H_{\sigma}f\epsilon \widetilde{u_{\varphi}}, \\
    H_{\sigma}\partial_{t}(\epsilon \widetilde{u_{\varphi}}) +\frac{gH_{\sigma}}{R}\partial_{\varphi}(\epsilon \widetilde{h}) = - H_{\sigma}f\epsilon \widetilde{u_{\theta}},
\end{cases}
\end{equation}
\noindent which hereafter will be written as:
\begin{equation} \label{2DLinearRtotatingSWESphereDefinitive}
\begin{cases}
    \partial_{t}h+\frac{1}{R\sigma^2}\partial_{\theta}Q_{\theta}+\frac{1}{R \sigma}\partial_{\varphi}Q_{\varphi}=0, \\
    \partial_{t}Q_{\theta}+\frac{gH_{\sigma}}{R\sigma}\partial_{\theta}h-fQ_{\varphi}=0, \\
    \partial_{t}Q_{\varphi}+\frac{gH_{\sigma}}{R}\partial_{\varphi}h+fQ_{\theta}=0, 
\end{cases}
\end{equation}
\noindent and where we have renamed $h\equiv \epsilon \widetilde{h}$ to represent the height perturbation from the state at rest.

The system~(\ref{2DLinearRtotatingSWESphereDefinitive}) can be expressed in vector form as
\begin{equation} \label{2DLinearRtotatingSWESphereDefinitiveVectorSolvedSystem}
    \partial_{t}w+JF_{\theta}(W_0)\partial_{\theta}w+JF_{\varphi}(W_0)\partial_{\varphi}w+C(w)=0,
\end{equation}
being
\vspace{-1em}
{\small
\begin{align*}
    w &= \begin{pmatrix} h \\ Q_{\theta} \\ Q_{\varphi} \end{pmatrix}, \quad 
    W_0 = \begin{pmatrix} H_{\sigma} \\ 0 \\ 0 \\ \sigma \end{pmatrix}, \quad 
    C(w) = \begin{pmatrix} 0 \\ -fQ_{\varphi} \\ fQ_{\theta} \end{pmatrix}, \\[6pt]
    JF_{\theta}(W_0) &= \begin{pmatrix}
        0 & \frac{1}{R\sigma^2} & 0 \\
        \frac{gH_{\sigma}}{R\sigma} & 0 & 0 \\
        0 & 0 & 0
    \end{pmatrix}, \quad 
    JF_{\varphi}(W_0) = \begin{pmatrix}
        0 & 0 & \frac{1}{R\sigma} \\
        0 & 0 & 0 \\
        \frac{gH_{\sigma}}{R} & 0 & 0
    \end{pmatrix}.
\end{align*}
}
This is a hyperbolic system of balance laws where the source term is induced by the Coriolis force. For a given direction $\vec{n}_{i,j}=(n_{i,j}^{\theta},n_{i,j}^{\varphi})^{\mathrm{T}}$, the eigenvalues of the Jacobian $JF_{n_{i,j}}(W_0) = n^{\theta}_{i,j} JF_{\theta}(W_0) + n^{\varphi}_{i,j} JF_{\varphi}(W_0)$ associated to (\ref{2DLinearRtotatingSWESphereDefinitiveVectorSolvedSystem})  are prescribed:
\vspace{-0.8em}
{\small
\begin{equation}
\label{EigenvaluesLinearSystem}
\lambda_1 = -\frac{1}{R} \sqrt{gH \left( \frac{(n_{i,j}^{\theta})^2}{\sigma^2} + (n_{i,j}^{\varphi})^2 \right)}, \quad 
\lambda_2 = 0, \quad 
\lambda_3 = \frac{1}{R} \sqrt{gH \left( \frac{(n_{i,j}^{\theta})^2}{\sigma^2} + (n_{i,j}^{\varphi})^2 \right)},
\end{equation}
}

\section{Numerical Scheme} \label{sec:3}
%
%
%
%
%
%
The semi-discrete high-order spatial numerical method implemented in this work is based on a first-order numerical scheme~\cite{Castro2009, CastroDiaz2012, Castro2013} and reconstruction operators~\cite{Leer1979, Harten1997, Gallardo2011, Cravero2015, Cravero2017, CastroDiaz2018}, following the procedure detailed in~\cite{Castro2017}.

To provide the expression of a semi-discrete high-order spatial method for~(\ref{2DLinearRtotatingSWESphereDefinitiveVectorSolvedSystem}), the computational domain $D = [-\pi,\pi]\times (-\frac{\pi}{2},\frac{\pi}{2})$ in the $\theta$--$\varphi$ plane is partitioned into volumes $\mathcal{T} = \{V_i\}_{i=1}^N$. Each point is denoted as $\textbf{x} = (\theta, \varphi)$, and each volume is defined as $V_{i}=[\theta_{i-\frac{1}{2}},\theta_{i+\frac{1}{2}}]\times[\varphi_{i-\frac{1}{2}},\varphi_{i+\frac{1}{2}}]$. Each pair of volumes $V_i, V_j$ either shares a common edge $E_{i,j}$, a common vertex, or their intersection is empty. In the case of a common edge $E_{i,j}$, the vector $\vec{n}_{i,j}=(n_{i,j}^{\theta},n_{i,j}^{\varphi})^{\mathrm{T}}$ represents the unit normal vector to $E_{i,j}$ pointing from $V_i$ to $V_j$. The quantities $|V_i|$ and $|E_{i,j}|$ represent the area of $V_i$ and the length of $E_{i,j}$, respectively. The set of indices of the four neighboring volumes sharing an edge with a given cell $V_i$ is defined as $\mathcal{N}_i$.

Following a similar approach to that in~\cite{Castro2017}, the semi-discrete numerical scheme (with time dependence omitted for notational simplicity) can be written in conservation form as:
{\small
\begin{equation} \label{semidiscreteNumericalScheme}
\begin{split} 
w_{i}'(t) = -\frac{1}{|V_{i}|} \bigg[ \sum_{j\in\mathcal{N}_{i}}  \int_{E_{i,j}} \mathbb{F}_{n_{ij}}(w_{i,j}^{-}(\gamma),w_{i,j}^{+}(\gamma))\, d\gamma 
+ \int_{V_i} C(P_{i,w}(\textbf{x})) \, d\textbf{x} \bigg],
\end{split}
\end{equation}
}
%
%
\noindent where $w_{i}(t) = (h_{i}(t), Q_{\theta, i}(t), Q_{\varphi, i}(t))^{\mathrm{T}}$ is the approximation of the cell average of the solution in volume $V_i$ at time $t$. The terms $P_{i,w}(\textbf{x}) = (p_{h,i}(\textbf{x}), p_{Q_{\theta,i}}(\textbf{x}), p_{Q_{\varphi,i}}(\textbf{x}))^{\mathrm{T}}$ and $w_{i,j}^{\pm}(\gamma) = (h_{i,j}^{\pm}(\gamma), Q_{\theta,i,j}^{\pm}(\gamma), Q_{\varphi,i,j}^{\pm}(\gamma))^{\mathrm{T}}$ represent the polynomial reconstructions of the averages $\{h_{i}\}$, $\{Q_{\theta,i}\}$, and $\{Q_{\varphi,i}\}$ at $\textbf{x} \in \mathring{V}_i$, and the reconstructed left and right states at $\gamma \in E_{i,j}$, respectively. The term $\mathbb{F}_{n_{ij}}$ accounts for the numerical flux in the normal direction across the edge $E_{i,j}$ at $\gamma \in E_{i,j}$; in particular, Rusanov flux is used:
{\small
\begin{equation} \label{NumericalFlux}
\begin{split}
\mathbb{F}_{n_{ij}}(w_{i,j}^{-}(\gamma),w_{i,j}^{+}(\gamma)) = JF_{n_{i,j}}(W_0)\frac{w_{i,j}^{-}(\gamma)+w_{i,j}^{+}(\gamma)}{2} - \frac{|\lambda_{ij}|}{2}(w_{i,j}^{+}(\gamma)-w_{i,j}^{-}(\gamma)),  
\end{split}
\end{equation}
}
\noindent being $JF_{n_{i,j}}(W_0) = n^{\theta}_{i,j} JF_{\theta}(W_0) + n^{\varphi}_{i,j} JF_{\varphi}(W_0)$ the Jacobian in the normal direction, and $\lambda_{ij} = \lambda_3$ from (\ref{EigenvaluesLinearSystem}).



In practice, the integrals appearing in~(\ref{semidiscreteNumericalScheme}) are approximated using quadrature formulas with an order equal to or greater than that of the reconstruction operators. This results in the following general expression:
\begingroup
\small
\begin{equation} \label{semidiscreteNumericalSchemeUsingQuadrature}
\begin{split} 
w_{i}'(t) = -\frac{1}{|V_{i}|} \bigg[ &\sum_{j\in\mathcal{N}_{i}} \bigg( |E_{i,j}| \sum_{l=0}^k \alpha_l \mathbb{F}_{n_{ij}}\big(w_{i,j}^{-}(\gamma_{i,j}^l),w_{i,j}^{+}(\gamma_{i,j}^l)\big) \bigg) + |V_i| \sum_{l=0}^K \beta_l C\big(P_{i,w}(\textbf{x}_{i}^l)\big) \bigg],
\end{split}
\end{equation}
\endgroup
%

\noindent where $\{\gamma_{i,j}^l \}_{l=0}^k$ and $\{\alpha_{l}\}_{l=0}^k$ represent the quadrature points and weights of the formula applied to $E_{i,j}$, while $\{\textbf{x}_{i}^l\}_{l=0}^K$ and $\{\beta_{l}\}_{l=0}^K$ are the corresponding points and weights for the quadrature formula applied to $V_i$. Additionally, the volume quadrature rule can be used to compute the initial cell averages of the conserved variables $w_i^{0}$.

The time discretization is carried out by applying a Total Variation Diminishing Runge-Kutta (TVD RK) time integrator~\cite{Gottlieb1998} to the ODE system~\eqref{semidiscreteNumericalSchemeUsingQuadrature}. Two numerical schemes are proposed in this work: (i) a first-order scheme in space, based on a constant reconstruction operator and a forward Euler time integrator; and (ii) a second-order scheme in space, using a MUSCL reconstruction operator~\cite{Leer1979} coupled with a slope limiter~\cite{Serna2005} and a second-order TVD RK time integrator. Both schemes use the midpoint quadrature rule. Specifically, setting $\textbf{x}_{i,j}$ as the midpoint of edge $E_{i,j}$ and $\textbf{x}_i = (\theta_i, \varphi_i)$ as the centroid of volume $V_i$, the expression~\eqref{semidiscreteNumericalSchemeUsingQuadrature} for both schemes is determined by the parameter values $k = 0, \quad K = 0, \quad \beta_0 = 1, \quad \alpha_0 = 1, \quad \gamma_{i,j}^0 = \textbf{x}_{i,j}, \quad \textbf{x}_i^0 = \textbf{x}_i.$


\section{Geostrophic equilibrium and well-balanced reconstructions} \label{sec:4}

As discussed in the introduction, geostrophic equilibrium is a stationary state that plays a fundamental role in the dynamics of large-scale geophysical flows, particularly in the asymptotic regime characterized by small and comparable Froude and Rossby numbers. This section first derives the expression for geostrophic equilibrium in spherical coordinates. We then describe the construction of well-balanced reconstruction operators designed to preserve this equilibrium with high-order accuracy.
A standard reconstruction operator is not inherently well-balanced, as the steady states to be preserved generally do not match the polynomial representation that standard reconstruction operators are capable of capturing. However, following the strategies presented in~\cite{Castro2008a, Castro2020}, it is possible to modify standard operators to obtain well-balanced reconstruction operators.
Finally, we provide a theoretical result demonstrating the well-balanced behavior of the designed numerical schemes.

\subsection{Geostrophic equilibrium in spherical coordinates} \label{sec:4.1}
There are several methods for deriving the geostrophic equilibrium equations, both in Cartesian and spherical coordinates. One approach is based on scale analysis: in the synoptic and mesoscale regimes, the smallness of the Rossby number allows the nonlinear advective terms in the rotating, incompressible, inviscid, homogeneous Navier--Stokes equations to be neglected at leading order~\cite{Vallis2017, Zeitlin2018}. This yields a balance between the Coriolis force and the pressure gradient, known as geostrophic balance.
Another approach is to linearize the 2D RNLSWE around a background state of constant positive height and zero velocities, and then identify the stationary states of the resulting linear system~\cite{Majda2012}. This is exactly what is done in Section~\ref{sec:2}; therefore, the expression for the geostrophic equilibrium in terms of conserved variables is obtained from the stationary states of the 2D RSWE system~(\ref{2DLinearRtotatingSWESphereDefinitive}):

\begin{equation} \label{spherical_geostrophicConserved}
\begin{cases}
    \partial_{\theta}\big(\frac{Q_{\theta}}{\sigma}\big)+\partial_{\varphi}Q_{\varphi}=0, \\
    gH\partial_{\theta} h = RfQ_{\varphi}, \\
    gH\partial_{\varphi} h = -Rf\frac{Q_{\theta}}{\sigma}.
\end{cases}
\end{equation}


\noindent The steady system~(\ref{spherical_geostrophicConserved}) represents the geostrophic equilibrium in spherical coordinates. The first equation accounts for the divergence-free condition of the velocity field within the spherical geometry framework, while the remaining two equations describe the balance between the pressure gradient and the Coriolis force, explicitly accounting for Earth's curvature.

\subsection{Local linear well-balancing} \label{sec:4.2}
The numerical scheme~(\ref{semidiscreteNumericalScheme}) presented in Section~\ref{sec:3} is designed to provide a high-order approximation of the geostrophic equilibrium~(\ref{spherical_geostrophicConserved}) whenever the solution is close to it. To address this, we first introduce the definition of an exactly well-balanced reconstruction operator, extracted from~\cite{Castro2020} and extended here to the two-dimensional case.

\begin{definition} 
Given a stationary solution $w$ of the system of balance laws 
{\small
\vspace{-0.8em}
\begin{equation*}
\partial_t w+\partial_x F_{1}(w) + \partial_y F_{2}(w) = S_{1}(w) \partial_x H + S_{2}(w) \partial_y H,
\end{equation*}

}
\vspace{-0.5em}
the reconstruction operator is said to be exactly well-balanced for $w$ if
{\small
\vspace{-0.8em}
\begin{equation*}
P_i(x,y;\{\overline{w}_j\}_{j\in\mathcal{S}_i})=w(x,y), \quad \forall (x,y) \in V_{i}=[x_{i-\frac{1}{2}},x_{i+\frac{1}{2}}]\times[y_{i-\frac{1}{2}},y_{i+\frac{1}{2}}], \, \forall i,
\end{equation*}

}
\vspace{-0.5em}
where either $\overline{w}_j=\frac{1}{|V_j|} \int_{V_j}w(x,y) \, dx dy$, or $\overline{w}_j$ is an approximation of the exact 

cell average given by a quadrature formula.
\end{definition}

The general well-balanced reconstruction strategy is presented in the following subsection.

\subsubsection{Well-balanced reconstructions} \label{WB_reconstructions}
%
Following the procedure described in \cite{Castro2020}, a standard reconstruction operator can be modified to make it well-balanced for the specific steady states of interest. We use the notation $\mathbf{x}=(\theta,\varphi)$ and $P_i(\mathbf{x})=P_i(\mathbf{x};\{\overline{w}_j\}_{j\in\mathcal{S}_i})$ to represent a generic standard reconstruction operator applied to the cell averages $\overline{w}_j$ belonging to a particular stencil $\mathcal{S}_i$: $\mathcal{S}_i=\{i\}$ for the first-order schemes, and $\mathcal{S}_i=\{i,N,S,E,W\}$ for the second-order ones, where $N$, $S$, $E$, and $W$ correspond to the neighboring cells of $V_i$ in the northern, southern, eastern, and western directions. The reconstruction procedure adopts the following strategy: given the cell averages $\{h_i \}$, $\{Q_{\theta,i} \}$, $\{Q_{\varphi,i} \}$, and $\{\overline{\sigma}_i \}$, 
\vspace{0.5em}
\begin{enumerate}
    \item \textbf{Defining local steady state and fluctuations.} 
    Denote by $(h^*, Q_{\theta}^*, Q_{\varphi}^*)$ a local solution of system (\ref{spherical_geostrophicConserved}) at volume $V_i$, such that $\frac{1}{|V_i|}\int_{V_i} \xi^* \, d\mathbf{x} = \xi_{i}$, $\xi \in \{h,Q_{\theta},Q_{\varphi}\}$.
    For $j \in \mathcal{S}_i$, compute the fluctuations:
    {\small
    \begin{equation} \label{WBFluctuations}
    f_j^{\,\xi} = \xi_j-\frac{1}{|V_j|}\int_{V_j}\xi^{*} \, d\mathbf{x},
    \end{equation}
    }
    
    \noindent where the integral is approximated using the corresponding quadrature rule. 
    Note that, by construction, $f_i^{\,\xi}=0$ at the central volume $V_i$, whereas $f_j^{\,\xi}$ is in general nonzero for $j \in \mathcal{S}_i \setminus \{i\}$.
    \item \textbf{Fluctuation reconstruction.} 
    For each unknown $\xi \in \{h,Q_{\theta},Q_{\varphi}\}$, apply the reconstruction operator to the fluctuation values $\{f_j^{\,\xi}\}_{j\in \mathcal{S}_i}$ obtained from ~(\ref{WBFluctuations}) to define the fluctuation polynomials at cell $V_i$:
    \begin{equation} \label{FluctuationPolynomials}
    p_{f_{i}^{\,\xi}}(\mathbf{x}) = P_i(\mathbf{x};\{f_{j}^{\, \xi}\}),
    \end{equation}

    \item \textbf{Reconstruction of variables.}
    Define the reconstruction functions for each unknown $\xi \in \{h,Q_{\theta},Q_{\varphi}\}$ at cell $V_i$ as:
    \begin{equation} \label{WBReconstruction}
    p_{\xi,i}(\mathbf{x}) = p_{f_{i}^{\,\xi}}(\mathbf{x})+\xi^{*}(\mathbf{x}).
    \end{equation}
\end{enumerate}

One possible approach is to apply the well-balanced reconstruction strategy directly to the actual steady states of system~(\ref{2DLinearRtotatingSWESphereDefinitive}). However, this approach is overly complex, as the steady states of~(\ref{2DLinearRtotatingSWESphereDefinitive}) involve a non-zero velocity field. Instead, the idea is to obtain a local solution of~(\ref{spherical_geostrophicConserved}) and use it as a substitute for the steady state in the first step of the strategy (computing fluctuations in~(\ref{WBFluctuations})) and in the third step (defining reconstructions in~(\ref{WBReconstruction})). Therefore, the proposed approach is to seek first- and second-order local approximations of the geostrophic solutions and use them as replacements for the steady state in the general strategy. 

To put this idea into practice, two strategies for obtaining local approximations of the geostrophic equilibrium~(\ref{spherical_geostrophicConserved}) are outlined in the upcoming subsections. These strategies share the same fundamental approach: preserving a local approximation of the mass-flux field and an approximation of the free surface (one order higher), such that its gradient balances the Coriolis force.

\subsubsection{Finding approximate local geostrophic equilibria for the first-order scheme} \label{sec:4.2.2}
As explained in the previous subsection, we seek an approximate solution $(h^{*}, Q_{\theta}^{*}, Q_{\varphi}^{*})^{\mathrm{T}}$ of~(\ref{spherical_geostrophicConserved}) for a fixed latitude. For the implementation of the first-order scheme, the strategy is to find a first-order approximation of the mass fluxes, i.e., set:
\vspace{-0.5em}
{\small
\begin{equation} \label{localVelocityFieldFirstOrder}
    Q_{\theta}^{*} = Q_{\theta,i}, \quad
    Q_{\varphi}^{*} = Q_{\varphi,i},
\end{equation}
}

\noindent where $Q_{\theta,i}$ and $Q_{\varphi,i}$ are the averages over the volume $V_i$. Then, (\ref{spherical_geostrophicConserved}) is used to derive the water thickness expression:
\vspace{-0.5em}
{\small
\begin{equation} \label{localhFirstOrder}
h^{*}(\theta,\varphi) = h_i + \frac{R f_i}{gH} \left( Q_{\varphi,i}(\theta - \theta_i) - \frac{Q_{\theta,i}}{\sigma_i}(\varphi - \varphi_i) \right),
\end{equation}
}
\vspace{-1em}

\noindent being $f_i = 2\, \Omega \sin \varphi_i$, $\sigma_i = \cos \varphi_i$, and $(\theta_i, \varphi_i)$ is the center of the volume $V_i$. 
Note that we have fixed the integration constant by imposing that the average value of $h^{*}$ over cell $V_i$ must coincide with the average provided by the numerical scheme, i.e., $\frac{1}{|V_i|} \int_{V_i} h^{*} \, d\mathbf{x} = h_i$.

\subsubsection{Finding approximate local geostrophic equilibria for the second-order scheme} \label{sec:4.2.3}
Similarly, the strategy here is to find an approximate geostrophic solution $(h^{*}, Q_{\theta}^{*}, Q_{\varphi}^{*})^{\mathrm{T}}$ of~(\ref{spherical_geostrophicConserved}), specifically a second-order local mass-flux field of the form:
\vspace{-0.5em}
{\small
\begin{equation} \label{localVelocityFieldSecondOrder}
    Q_{\theta}^{*} = Q_{\theta}^0 + Q_{\theta}^1 (\theta - \theta_i) + Q_{\theta}^2 (\varphi - \varphi_i), \quad
    Q_{\varphi}^{*} = Q_{\varphi}^0 + Q_{\varphi}^1 (\theta - \theta_i) + Q_{\varphi}^2 (\varphi - \varphi_i),
\end{equation}
}

\noindent where $(\theta_i, \varphi_i)$ is the center of the volume $V_i$. System~(\ref{spherical_geostrophicConserved}) is then used to derive the water thickness expression:
\begin{equation} \label{localhSecondOrder}
\scalebox{0.87}{
$h^{*} = h_i - \frac{R f_i}{gH} \left[ -Q_{\varphi}^0(\theta - \theta_i) + \frac{Q_{\theta}^0}{\sigma_i}(\varphi - \varphi_i) + \frac{Q_{\theta}^1}{\sigma_i}(\theta - \theta_i)(\varphi - \varphi_i) - \frac{Q_{\varphi}^1}{2}(\theta - \theta_i)^2 + \frac{Q_{\theta}^2}{2\sigma_i}(\varphi - \varphi_i)^2 \right],$
}
\end{equation}
\vspace{-1.5em}

\noindent being $f_i = 2\, \Omega \sin \varphi_i$, and we have used the relation $Q_{\varphi}^2 = -\frac{Q_{\theta}^1}{\sigma_i}$, obtained from the divergence-free condition. 

To compute the coefficients $Q_{\theta}^0,\, Q_{\theta}^1,\, Q_{\theta}^2,\, Q_{\varphi}^0,\, \mbox{and }Q_{\varphi}^1$, different strategies may be employed. In this work, they are obtained by minimizing, in a least-squares sense, the distance between the averages of the linear mass-flux field over each volume of the computational stencil $\mathcal{S}_i$, and the corresponding averages provided by the numerical method. The procedure can be seen as imposing the conditions $\frac{1}{|V_j|}\int_{V_j} Q_{\theta}^{*} \, d\textbf{x} = Q_{\theta,j}$ and $\frac{1}{|V_j|}\int_{V_j} Q_{\varphi}^{*} \, d\textbf{x} = Q_{\varphi,j}$, for $j \in \mathcal{S}_i$, which for the central volume yields $Q_{\theta}^0 = Q_{\theta,i}$ and $Q_{\varphi}^0 = Q_{\varphi,i}$, and then use $Q_{\varphi}^2 = -\frac{Q_{\theta}^1}{\sigma_i}$ to obtain a system $AX=B$ for the remaining coefficients $X=(Q_{\theta}^1, \, Q_{\theta}^2, \, Q_{\varphi}^1)^{T}$ that is solved by least squares. The exact solution is:
\begin{equation}
\begin{aligned}
&Q_{\theta}^0 = Q_{\theta,i}, \quad & Q_{\varphi}^0 &= Q_{\varphi,i}, \\
&Q_{\theta}^1 = \frac{\sigma_i^2\Delta\theta^2\,D_{\theta} - \sigma_i\Delta\varphi^2\,D_{\varphi}}{\sigma_i^2\Delta\theta^2+\Delta\varphi^2}, \quad & Q_{\varphi}^1 &= \frac{Q_{\varphi,E}-Q_{\varphi,W}}{2\Delta\theta}, \\
&Q_{\theta}^2 = \frac{Q_{\theta,N}-Q_{\theta,S}}{2\Delta\varphi}, \quad & Q_{\varphi}^2 &= -\frac{Q_{\theta}^1}{\sigma_i},
\end{aligned}
\end{equation}
where $D_{\theta}$ and $D_{\varphi}$ denote the standard centered differences along the $\theta$ and $\varphi$ directions, respectively:
\begin{equation}
D_{\theta} = \frac{Q_{\theta,E}-Q_{\theta,W}}{2\Delta\theta}, \qquad D_{\varphi} = \frac{Q_{\varphi,N}-Q_{\varphi,S}}{2\Delta\varphi}.
\end{equation}



\subsubsection{Linear well-balanced behavior}\label{sec:4.2.4}
In the previous work \cite{GonzalezPino2026}, the asymptotically well-balanced behavior of the numerical schemes designed for the complete nonlinear system~(\ref{2DRotatingSWESphere}) is proven, stating that the schemes are well-balanced as the Rossby number tends to zero under specific conditions.
In the present work, as we address the linearized version~(\ref{2DLinearRtotatingSWESphereDefinitive}), the analogous conclusion is that—following the strategy outlined above, which combines the general reconstruction procedure with the computed local geostrophic equilibrium as a substitute for a local stationary solution—we can prove a linearly well-balanced behavior of the first- and second-order numerical schemes.

\begin{theorem} \label{theo:AWB}
The numerical scheme~(\ref{semidiscreteNumericalSchemeUsingQuadrature}), along with the reconstruction functions defined in subsection~\ref{WB_reconstructions}, is well-balanced for polynomial geostrophic equilibria of the form~(\ref{localVelocityFieldFirstOrder})--(\ref{localhFirstOrder}) or~(\ref{localVelocityFieldSecondOrder})--(\ref{localhSecondOrder}). 
\end{theorem}
\noindent The proof is a straightforward verification that $w_{i}'(t)=0$ when the initial condition is of the form~(\ref{localVelocityFieldFirstOrder})--(\ref{localhFirstOrder}) or~(\ref{localVelocityFieldSecondOrder})--(\ref{localhSecondOrder}), as the fluctuation polynomials~(\ref{FluctuationPolynomials}) are identically zero.

\section{Linear dispersion law and amplification diagram} \label{sec:5}
The linear dispersion relation for the system~(\ref{2DLinearRtotatingSWESphereDefinitive}) can be derived by seeking planar harmonic solutions of the form:
\begin{equation} \label{planarTravelingWaves}
h=\widetilde{h}\,e^{i(Rk_{\theta}\theta+Rk_{\varphi}\varphi-\omega t)}, \quad Q_{\theta}=\widetilde{Q_{\theta}}\,e^{i(Rk_{\theta}\theta+Rk_{\varphi}\varphi-\omega t)}, \quad Q_{\varphi}=\widetilde{Q_{\varphi}}\,e^{i(Rk_{\theta}\theta+Rk_{\varphi}\varphi-\omega t)},
\end{equation}
\noindent and imposing that the determinant of the resulting linear system must be zero. This leads to the relation:
{\small
\[
\omega\left[\omega^2 - f^2 - gH\left(\frac{k_{\theta}^2}{\sigma^2} + k_{\varphi}^2 \right) \right] = 0.
\]
}

Thus, there is a zero-frequency mode $\omega = 0$, corresponding to the steady states. Additionally, we obtain the dispersion relation:
\begingroup
\small
\begin{equation}\label{ExactLinearDispersionRelation}
\omega^2 = f^2 + gH\left(\frac{k_{\theta}^2}{\sigma^2} + k_{\varphi}^2 \right), \quad \text{or equivalently}, \quad \frac{\omega}{f} = \pm \sqrt{1 + R_d^2\left( \frac{k_{\theta}^2}{\sigma^2} + k_{\varphi}^2 \right)},
\end{equation}
\endgroup
\noindent where we have introduced the Rossby deformation radius $R_d = \frac{\sqrt{gH}}{f}$. The Rossby deformation radius provides a measure of the spatial scale at which wave behavior transitions between gravity-dominated and inertial-dominated dynamics.  All waves represented by this model are inertia-gravity waves (IGWs), meaning they are gravity waves modified by the Coriolis effect. If we define the total wavenumber as $k = \sqrt{\frac{k_{\theta}^2}{\sigma^2} + k_{\varphi}^2}$, then waves with scales shorter than $R_d$ (i.e., $k^2 \gg \frac{f^2}{gH}$) are mainly driven by gravity, whereas longer waves (i.e., $k^2 \ll \frac{f^2}{gH}$) behave like pure inertial waves, with angular frequency $\omega$ very close to $f$.

\subsection{Semi-discrete numerical schemes} 

Firstly, we analyze the dispersion relation for the semi-discrete scheme~(\ref{semidiscreteNumericalScheme}). Note that the specific expressions of the systems of ODEs prescribed in Sections~\ref{sec:5.1.1} and \ref{sec:5.1.2} were verified using symbolic computation software.

\subsubsection{First-order semi-discrete system of ODEs} \label{sec:5.1.1}
\begin{figure}[htbp]
    \centering
    \includegraphics[height=0.45\textwidth]{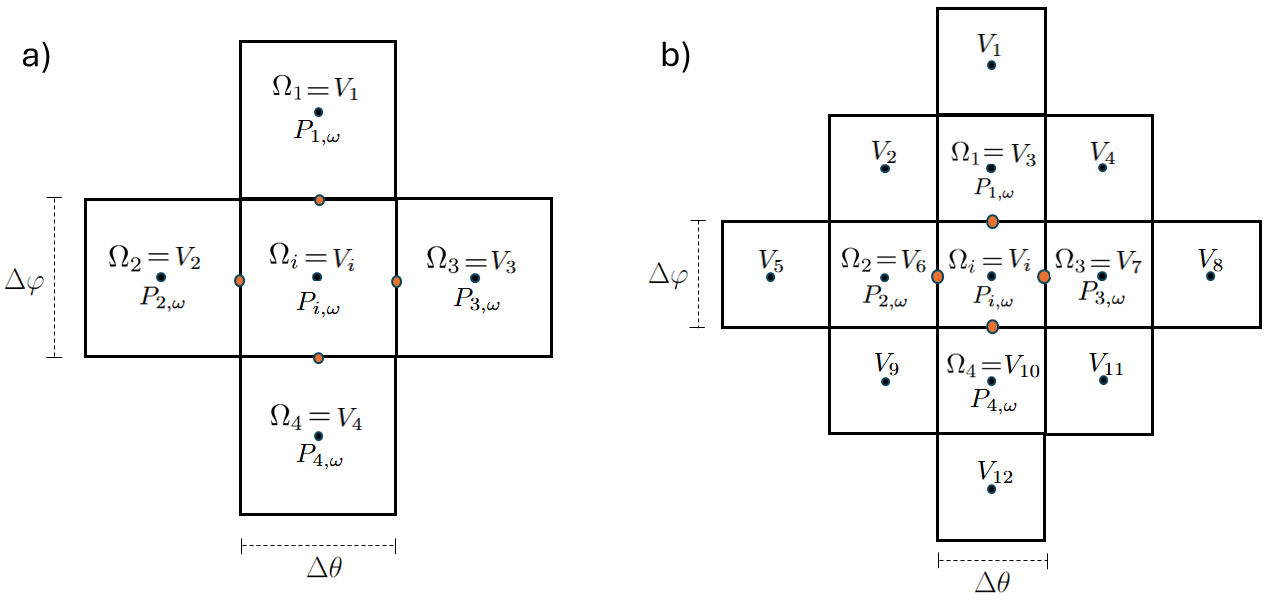}
    \caption{(a) Stencil used for the evolution of the approximate solution at volume $V_i$ with the first-order scheme.
    (b) Stencil used for the evolution at volume $V_i$ with the second-order scheme.
    Black dots indicate the centers of each cell, while orange dots mark the midpoints of the edges (intercell centers).
    The local geostrophic equilibrium reconstructions are defined over auxiliary volumes $\Omega_j$, whose correspondence with the computational volumes $V_i$ is illustrated in the figure. \label{FullStencils}}
\end{figure}

The stencil for the evolution of the approximate solution at volume $V_i$ for the first-order scheme is shown in Figure~\ref{FullStencils}a. Let $P_{j,\omega}$ denote the reconstruction polynomial at volume $\Omega_j$, with $j \in \{1,2,3,4,i\}$, where each component is defined as in~(\ref{WBReconstruction}). The notation for the local geostrophic equilibrium at volume $\Omega_j$ is given by:
\begin{equation}
\begin{cases}
    h_j^{*}=h_j+\frac{R f_j}{gH}\bigg( (Q_{\varphi}^0)_{\Omega_j}(\theta-\theta_j)-\frac{(Q_{\theta}^0)_{\Omega_j}}{\sigma_j}(\varphi-\varphi_j)\bigg), \\
    Q_{\theta,j}^{*}=(Q_{\theta}^0)_{\Omega_j}, \\
    Q_{\varphi,j}^{*}=(Q_{\varphi}^0)_{\Omega_j},
\end{cases}
\end{equation}
\noindent where $(Q_{\theta}^0)_{\Omega_j}$ and $(Q_{\varphi}^0)_{\Omega_j}$ are either zero (in the case of the non-well-balanced scheme) or the corresponding averages over the volume $\Omega_j$ (in the well-balanced scheme). The parameters $f_j$ and $\sigma_j$ are evaluated at the center $(\theta_j, \varphi_j)$ of the corresponding volume. To proceed with the analysis, it is necessary to explicitly derive the expression of each component appearing in~(\ref{semidiscreteNumericalSchemeUsingQuadrature}). Straightforward algebraic manipulations lead to the following system of ODEs:
\begingroup
\small
\begin{equation} \label{generalSemiDiscreteFirstOrder}
\begin{cases}
\begin{aligned}
    h_{i}'(t) &= \frac{f R_d}{2\Delta \varphi R}(h_1 + h_4 - 2h_i)
    + \frac{f R_d}{2\Delta \theta R \sigma}(h_2 + h_3 - 2h_i) \\
    &\quad - \frac{1}{2\Delta \theta R \sigma^2}(Q_{\theta,3} - Q_{\theta,2})
    - \frac{1}{2\Delta \varphi R \sigma}(Q_{\varphi,1} - Q_{\varphi,4}) \\
    &\quad + \frac{1}{4\sigma R_d}\big((Q_{\varphi}^0)_{\Omega_2} - (Q_{\varphi}^0)_{\Omega_3}\big)
    + \frac{1}{4\sigma R_d}\big((Q_{\theta}^0)_{\Omega_1} - (Q_{\theta}^0)_{\Omega_4}\big)
\end{aligned}\\
\vphantom{\rule{0pt}{4em}}
\begin{aligned}
     Q_{\theta,i}'(t)&=fQ_{\varphi,i}+\frac{f^2 R_d^2}{2\Delta \theta R}\big(h_2-h_3\big)+\frac{f R_d}{2\Delta \varphi R}\big(Q_{\theta,1}+Q_{\theta,4}-2Q_{\theta,i} \big)\\
     &+\frac{f R_d}{2\Delta \theta R \sigma}\big(Q_{\theta,2}+Q_{\theta,3}-2Q_{\theta,i} \big)+\frac{f}{4}\big((Q_{\varphi}^0)_{\Omega_2}+(Q_{\varphi}^0)_{\Omega_3}-2(Q_{\varphi}^0)_{\Omega_i} \big)
\end{aligned}\\
\vphantom{\rule{0pt}{4em}}
\begin{aligned}
    Q_{\varphi,i}'(t)&=-fQ_{\theta,i}+\frac{f^2 R_d^2 \sigma}{2\Delta \varphi R}\big(h_4-h_1\big)+\frac{f R_d}{2\Delta \varphi R}\big(Q_{\varphi,1}+Q_{\varphi,4}-2Q_{\varphi,i} \big)\\
    &+\frac{f R_d}{2\Delta \theta R \sigma}\big(Q_{\varphi,2}+Q_{\varphi,3}-2Q_{\varphi,i} \big)-\frac{f}{4}\big((Q_{\theta}^0)_{\Omega_1}+(Q_{\theta}^0)_{\Omega_4}-2(Q_{\theta}^0)_{\Omega_i} \big)
\end{aligned}
\end{cases}
\end{equation}
\endgroup

\noindent where we have assumed that $f_j = f = 2\,\Omega \sin\varphi_i$ and $\sigma_j = \sigma = \cos\varphi_i$ for all $j \in \{1,2,3,4,i\}$, and we have omitted the time dependence of the averages on the right-hand side for clarity. The chosen notation emphasizes the role of the local geostrophic reconstruction in the resulting semi-discrete scheme. In particular, it clearly shows how the reconstruction contributes: there are additional terms in the mass equation—specifically, the last two terms—and in the momentum equations—the final terms in each—that stem solely from the inclusion of the geostrophic equilibrium in the reconstruction procedure.

\subsubsection{Second-order semi-discrete system of ODEs} 
\label{sec:5.1.2}
As before, let $P_{j,\omega}$ denote the reconstruction polynomial at volume $\Omega_j$, for $j \in \{1,2,3,4,i\}$ (the complete stencil associated with the evolution at volume $V_i$ is depicted in Figure~\ref{FullStencils}b). The notation for the local geostrophic equilibrium at volume $\Omega_j$ is:
\begingroup
\small
\begin{equation}
\begin{cases}
    h_j^{*}=h_j-\frac{Rf_j}{gH}\bigg[-(Q_{\varphi}^0)_{\Omega_j}(\theta-\theta_j)+\frac{(Q_{\theta}^0)_{\Omega_j}}{\sigma_j}(\varphi-\varphi_j)+\frac{(Q_{\theta}^1)_{\Omega_j}}{\sigma_j}(\theta-\theta_j)(\varphi-\varphi_j)\\
    \quad \quad \quad \quad \quad \quad \quad -\frac{(Q_{\varphi}^1)_{\Omega_j}}{2}(\theta-\theta_j)^2+\frac{(Q_{\theta}^2)_{\Omega_j}}{2\sigma_j}(\varphi-\varphi_j)^2\bigg], \\
    Q_{\theta,j}^{*} =(Q_{\theta}^0)_{\Omega_j}+(Q_{\theta}^1)_{\Omega_j}(\theta-\theta_j)+(Q_{\theta}^2)_{\Omega_j}(\varphi-\varphi_j), \\
    Q_{\varphi,j}^{*}=(Q_{\varphi}^0)_{\Omega_j}+(Q_{\varphi}^1)_{\Omega_j}(\theta-\theta_j)+(Q_{\varphi}^2)_{\Omega_j}(\varphi-\varphi_j),
\end{cases}
\end{equation}
\endgroup
\noindent where $f_j$ and $\sigma_j$ are evaluated at the center $(\theta_j,\varphi_j)$, and the coefficients of the local mass fluxes $(Q_{\theta}^l)_{\Omega_j}, (Q_{\varphi}^l)_{\Omega_j}$ for $l=0,1,2$, are either zero (non-well-balanced case) or the corresponding approximations:
{\small
\begin{align}
    &(Q_{\theta}^0)_{\Omega_j}=Q_{\theta,j},\quad (Q_{\theta}^1)_{\Omega_j}\approx\partial_{\theta}Q_{\theta}|_{\Omega_j}, \quad (Q_{\theta}^2)_{\Omega_j}\approx\partial_{\varphi}Q_{\theta}|_{\Omega_j}, \label{approx2ndorderQtita}\\
    &(Q_{\varphi}^0)_{\Omega_j}=Q_{\varphi,j},\quad (Q_{\varphi}^1)_{\Omega_j}\approx\partial_{\theta}Q_{\varphi}|_{\Omega_j}, \quad (Q_{\varphi}^2)_{\Omega_j}\approx\partial_{\varphi}Q_{\varphi}|_{\Omega_j}.\label{approx2ndorderQphi}
\end{align}
}

\noindent Recall that the strategies for computing the second-order approximations in~(\ref{approx2ndorderQtita}) and~(\ref{approx2ndorderQphi}) are suggested in Section~\ref{sec:4.2.3}. As before, in order to proceed with the analysis, it is necessary to explicitly compute the expression of each component in~(\ref{semidiscreteNumericalSchemeUsingQuadrature}). After straightforward but careful calculations, the resulting semi-discrete system of ODEs reads:
\begin{equation} \label{generalSemiDiscreteSecondOrder}
\scalebox{0.87}
{
$
\begin{cases}
\begin{aligned}
    h_{i}'(t) &= \tfrac{fR_d}{8\Delta\theta R\sigma} (-h_5 + 4h_6 + 4h_7 - h_8 - 6h_i) + \tfrac{fR_d}{8\Delta\varphi R} (-h_1 + 4h_{10} - h_{12} + 4h_3 - 6h_i) \\
    \quad &+ \tfrac{1}{8\Delta\theta R \sigma^2} (-Q_{\theta,5} + 6Q_{\theta,6} - 6Q_{\theta,7} + Q_{\theta,8}) + \tfrac{1}{8\Delta\varphi R \sigma} (Q_{\varphi,1} + 6Q_{\varphi,10} - Q_{\varphi,12} - 6Q_{\varphi,3}) \\
    \quad &+ \tfrac{\Delta\varphi}{16R_d \sigma} [2(Q_{\theta}^2)_{\Omega_i} - (Q_{\theta}^2)_{\Omega_1} - (Q_{\theta}^2)_{\Omega_4}] + \tfrac{\Delta\theta}{16R_d \sigma} [(Q_{\varphi}^1)_{\Omega_2} + (Q_{\varphi}^1)_{\Omega_3} - 2(Q_{\varphi}^1)_{\Omega_i}] \\[1.5em]
    Q_{\theta,i}'(t) &= \tfrac{f^2 R_d^2}{8\Delta \theta R} (-h_5 + 6h_6 - 6h_7 + h_8) + \tfrac{fR_d}{8\Delta\varphi R} (-Q_{\theta,1} + 4Q_{\theta,10} - Q_{\theta,12} + 4Q_{\theta,3} - 6Q_{\theta,i}) \\
    \quad &+ \tfrac{fR_d}{8\Delta\theta R \sigma} (-Q_{\theta,5} + 4Q_{\theta,6} + 4Q_{\theta,7} - Q_{\theta,8} - 6Q_{\theta,i}) + fQ_{\varphi,i} + \tfrac{f\Delta\theta}{16} [(Q_{\varphi}^1)_{\Omega_2} - (Q_{\varphi}^1)_{\Omega_3}] \\[1.5em]
    Q_{\varphi,i}'(t) &= \tfrac{f^2R_d^2 \sigma}{8\Delta\varphi R} (h_1 + 6h_{10} - h_{12} - 6h_3) + \tfrac{fR_d}{8\Delta\varphi R} (-Q_{\varphi,1} + 4Q_{\varphi,10} - Q_{\varphi,12} + 4Q_{\varphi,3} - 6Q_{\varphi,i}) \\
    \quad &+ \tfrac{fR_d}{8\Delta\theta R \sigma} (-Q_{\varphi,5} + 4Q_{\varphi,6} + 4Q_{\varphi,7} - Q_{\varphi,8} - 6Q_{\varphi,i}) - fQ_{\theta,i} + \tfrac{f\Delta\varphi}{16} [(Q_{\theta}^2)_{\Omega_1} - (Q_{\theta}^2)_{\Omega_4}]
\end{aligned}
\end{cases}
$
}
\end{equation}
\noindent where, once again, we have assumed $f_j=f=2\,\Omega \sin\varphi_i$ and $\sigma_j=\sigma=\cos\varphi_i$ for all $j\in\{1,2,3,4,i\}$. This choice of notation clarifies how the local reconstruction influences the final semi-discrete scheme. In particular, it becomes evident that there are specific contributions arising from the geostrophic reconstruction: the last two terms in the mass equation, and the last term in each of the momentum equations.

\subsubsection{Semi-discrete dispersion and amplification diagrams} \label{sec:5_semiDiscreteDiagrams} 
Similar to the procedure at the beginning of this section, we look for local planar harmonic solutions to systems~(\ref{generalSemiDiscreteFirstOrder}) and~(\ref{generalSemiDiscreteSecondOrder}) of the form:
\begin{equation} \label{localharmonicSemiDiscrete}
    (h_{i}(t), Q_{\theta,i}(t), Q_{\varphi,i}(t))^{\mathrm{T}} =e^{i(Rk_1\theta_i+Rk_2\varphi_i)} (\Psi_h(t), \Psi_{\theta}(t), \Psi_{\varphi}(t))^{\mathrm{T}}
\end{equation}
which lead, in both cases, to a linear system of ODEs:
\begin{equation} \label{localLinearSystemSemiDiscrete}
\Psi' = M \Psi, \quad M=M_1+M_2, \quad \Psi=(\Psi_h,\Psi_{\theta},\Psi_{\varphi})^{\mathrm{T}}.
\end{equation}
The explicit expressions of the matrices $M_1$ and $M_2$ for the four semi-discrete schemes, namely the linearly well-balanced ones (Geos-LWB1, Geos-LWB2) and their non-well-balanced counterparts (Geos-NWB1, Geos-NWB2), are provided in Appendix~\ref{sm:matrices}. We are now in a position to compare the exact linear dispersion relation given in~(\ref{ExactLinearDispersionRelation}) with the numerical dispersion relations derived from the semi-discrete schemes. In addition, a wave amplification diagram at a specific normalized time is presented to illustrate the behavior of the schemes.
To proceed, given wavenumbers $k_1, k_2$, the matrix $M$ admits three eigenvalues: a real eigenvalue $\lambda_1=\mu_g$ ($\mu_g <0$ in all cases shown in this work), associated with the slow geostrophic mode, and a pair of complex-conjugate eigenvalues $\lambda_{2,3}=\mu\pm i\,\omega$, associated with the inertia--gravity waves (see Appendix~\ref{sm:semiDiscrete} for details). 
For the exact system~(\ref{2DLinearRtotatingSWESphereDefinitive}), $\lambda_1=0$ (the geostrophic mode is stationary) and $\mu=0$; for the numerical schemes, $\mu_g$ and $\mu$ measure the 
numerical damping of the geostrophic and inertia--gravity modes, respectively.

For the sake of simplicity, we adopt the following assumptions:
(i) $\Delta\theta = \Delta\varphi = \Delta$;
(ii) $R_d = 2R\Delta$, i.e., the Rossby deformation radius spans at least two grid cells;
(iii) $\varphi_0$ is fixed, corresponding to a constant latitude;
(iv) $f = 2\,\Omega \sin \varphi_0$; and
(v) $\sigma = \cos \varphi_0$.
With these settings, we consider a discretization of the $(k_1, k_2)$-plane for $k_1, k_2 \geq 0$ and numerically compute the associated eigenvalues. We have adopted the strategy outlined in (\ref{sm:semiDiscrete}) to compare the approximate dispersion and amplification diagrams with the exact ones presented in the figures throughout this section. In particular, the diagrams are displayed along one-dimensional slices of the $(k_1,k_2)$-plane: given a unit vector $d=(d_1,d_2)$, with $d_1,d_2\geq 0$, which prescribes the direction of the wavenumber vector, we set $k=(k_1,k_2)=\|k\|\,d$, where $\|k\|=\sqrt{k_1^2+k_2^2}$ is the total wavenumber, and the results are plotted as functions of the normalized wavenumber $\frac{\|k\|R\Delta}{\sqrt{2}\pi}\in[0,1]$.

\begin{figure}[htbp]
    \centering
    \includegraphics[height=0.40\textwidth]{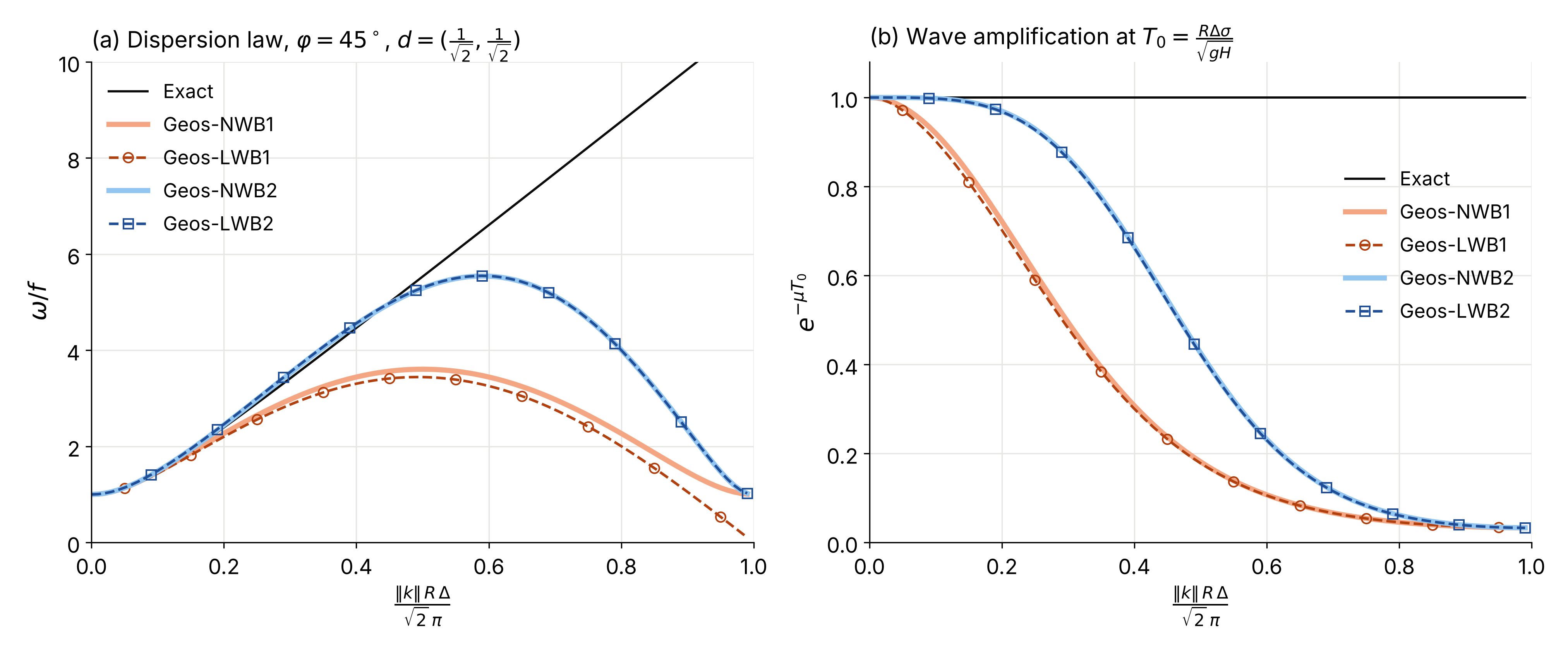}
    \caption{Dispersion and amplification diagrams of the inertia--gravity waves for the four semi-discrete numerical schemes: the linearly well-balanced ones (Geos-LWB1, Geos-LWB2) and their non-well-balanced counterparts (Geos-NWB1, Geos-NWB2). (a) Dispersion law at a fixed latitude $\varphi=45^{\circ}$ and direction of the wavenumber vector $d=(\frac{1}{\sqrt{2}}, \frac{1}{\sqrt{2}})$. (b) Wave amplification diagram at the normalized time $T_0=\frac{R \Delta \sigma}{\sqrt{gH}}$. Colors identify the order of the scheme and line styles the reconstruction (non-well-balanced: thick solid lines; linearly well-balanced: dashed lines with markers).\label{SemiDiscreteGraphs}}
\end{figure}

Figure~\ref{SemiDiscreteGraphs}a presents a comparison between the exact dispersion relation of the inertia--gravity waves and those obtained from the four numerical schemes, evaluated at 
the fixed latitude $\varphi_0 = 45^{\circ}$ and in the direction of the wavenumber vector given by $d=(\frac{1}{\sqrt{2}}, \frac{1}{\sqrt{2}})$ (i.e., $k_1=k_2$), while 
Figure~\ref{SemiDiscreteGraphs}b shows the corresponding amplification diagrams. It is evident that the second-order schemes provide a significantly better approximation to the exact dispersion relation, 
maintaining accuracy for larger values of $\|k\|$, and that they are less diffusive over a wider spectrum of wavenumbers. In contrast, the geostrophic reconstruction has a minor influence on the inertia--gravity waves: the curves of Geos-NWB2 and Geos-LWB2 are almost superimposed (the relative difference between their dispersion relations is below $0.7\%$ over the whole range of wavenumbers, and the difference between their amplification factors is below $3.2\times10^{-3}$), and Geos-LWB1 yields slightly lower frequencies than Geos-NWB1 (relative differences below $5\%$ for $\frac{\|k\|R\Delta}{\sqrt{2}\pi}\leq 0.5$), with amplification factors that differ by less than $2.1\times10^{-2}$. This is the expected behavior: inertia--gravity waves are fast, divergent motions far from the geostrophic equilibrium, which is the state that the linearly well-balanced reconstructions are designed to preserve. Finally, all semi-discrete schemes damp the waves (amplification tends to zero) in the range of wavenumbers where the dispersion relation is poorly captured.

\begin{figure}[htbp]
    \centering
    \includegraphics[width=\textwidth]{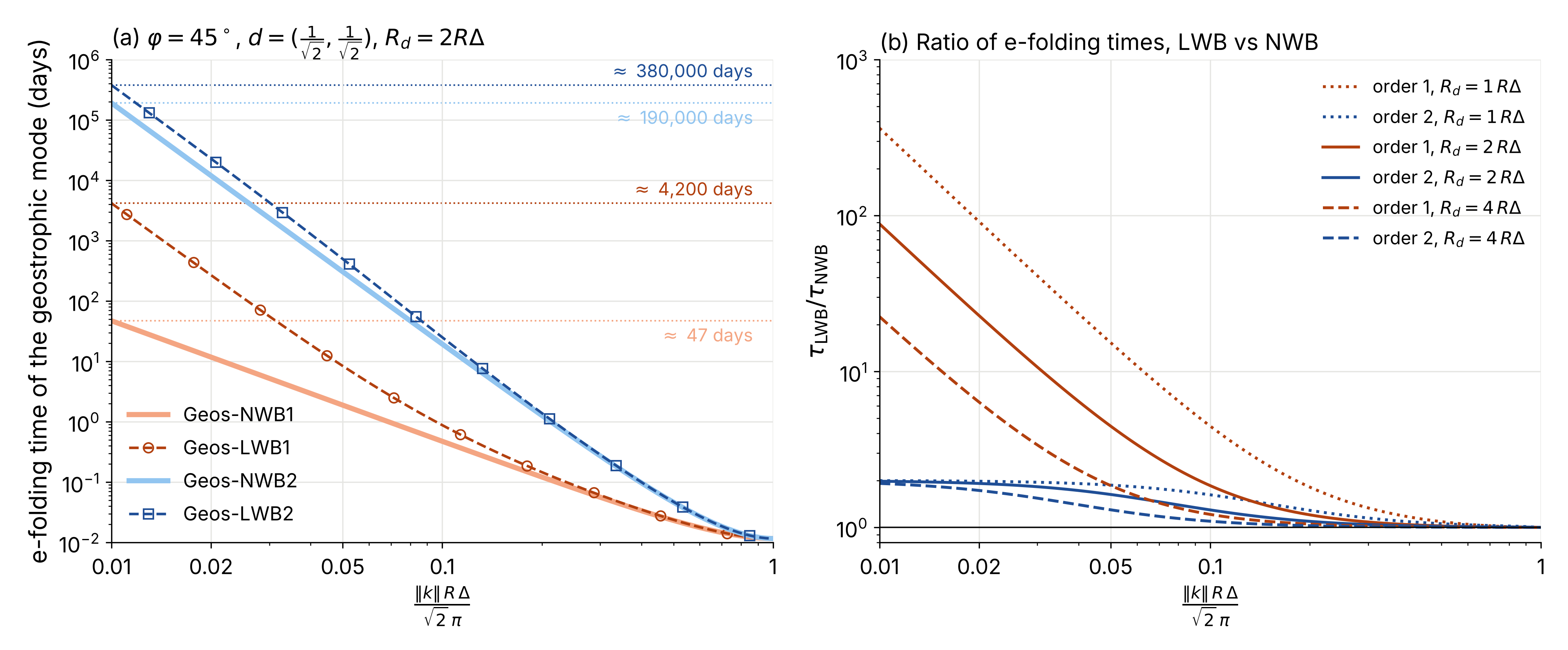}
    \caption{Numerical damping of the geostrophic (slow) mode of the semi-discrete schemes at $\varphi_0=45^{\circ}$ and direction $d=(\frac{1}{\sqrt{2}}, \frac{1}{\sqrt{2}})$. (a) e-folding time $\tau=-1/\mu_g$ (in days) for $R_d=2R\Delta$. (b) Ratio between the e-folding times of the linearly well-balanced schemes and those of their non-well-balanced counterparts, $\tau_{\mathrm{LWB}}/\tau_{\mathrm{NWB}}$, for the first-order (orange) and second-order (blue) schemes and $R_d/(R\Delta)\in\{1,2,4\}$.\label{GeostrophicMode}}
\end{figure}

The benefits of the geostrophic reconstruction become apparent when the slow mode $\lambda_1=\mu_g$ is examined. Figure~\ref{GeostrophicMode} displays the e-folding time $\tau=-1/\mu_g$ of the geostrophic mode, i.e., the time after which its amplitude is reduced by a factor $e$, for the four schemes, under the same assumptions as in Figure~\ref{SemiDiscreteGraphs}. Note that $f\tau$ only depends on $\frac{\|k\|R\Delta}{\sqrt{2}\pi}$, $d$, $\varphi_0$, and $R_d/(R\Delta)$, 
so that the values in days correspond to $\varphi_0=45^{\circ}$ and to any mesh with $R_d=2R\Delta$. 
The linearly well-balanced reconstructions reduce the numerical damping of the geostrophic mode, the 
improvement being largest for the well-resolved long waves, which are the most relevant ones in 
large-scale geophysical flows. For the first-order schemes, the e-folding time increases from $11.8$ 
to $268.6$ days for $\frac{\|k\|R\Delta}{\sqrt{2}\pi}=0.02$, and from $1.9$ to $8.4$ days for 
$\frac{\|k\|R\Delta}{\sqrt{2}\pi}=0.05$: Geos-NWB1 destroys a geostrophic balanced state within 
a few days, whereas Geos-LWB1 preserves it over much longer times. For the second-order schemes, 
the numerical damping is much smaller and the geostrophic reconstruction approximately doubles the 
e-folding time in the long-wave limit (e.g., from $307$ to $498$ days for 
$\frac{\|k\|R\Delta}{\sqrt{2}\pi}=0.05$). Figure~\ref{GeostrophicMode}b shows that this behavior 
is robust with respect to the mesh resolution: the ratio $\tau_{\mathrm{LWB}}/\tau_{\mathrm{NWB}}$ is 
larger than one and, for the first-order schemes, it grows as the mesh becomes coarser with respect to 
the Rossby deformation radius, whereas it tends to two for the second-order schemes. Since Rossby waves 
are the slow, quasi-geostrophic modes that emerge from the latitudinal variation of $f$ (frozen in this 
local analysis), this mechanism is consistent with the better preservation of Rossby waves structure 
provided by the linearly well-balanced schemes in Section~\ref{sec:6}.

\subsection{Explicit numerical schemes}\label{subsec:explicitSchemes}
This subsection is devoted to the analysis of the dispersion and amplification diagrams corresponding to the fully discrete versions of the four numerical schemes considered in this work. The CFL condition is given by:
{\small
\[
\Delta t = \mathrm{CFL}\frac{R \sigma \Delta \theta \Delta \varphi}{\sqrt{gH}(\Delta \theta+\Delta\varphi)}.
\]
}
If we further assume $\Delta\theta=\Delta\varphi=\Delta$, then it becomes:
{\small
\begin{equation} \label{simplifiedCFL}
\Delta t=\mathrm{CFL} \frac{R\,\sigma\,\Delta}{2\sqrt{gH}}, \quad \mbox{where}\quad \mathrm{CFL}\leq1.
\end{equation}
}

\noindent To proceed with the analysis, two different time integrators are proposed for application to the linear system~(\ref{localLinearSystemSemiDiscrete}): (i) forward Euler and (ii) second-order TVD Runge-Kutta methods. In either case, applying a time integrator to system~(\ref{localLinearSystemSemiDiscrete}) leads to an iterative method $\Psi^{n+1} = A \Psi^n$,
where the iteration matrix $A$ depends on the chosen time integrator. In our case, the different matrices used here are:
\begin{enumerate}
    \item[(i)] \textbf{Forward Euler}: $A=I+\Delta tM$.
    \item[(ii)] \textbf{Second-order TVD Runge-Kutta}: $A=\frac{1}{2}\big(I+(I+\Delta tM)^2\big)$.
\end{enumerate}


\noindent Following an analogous approach as in Section~\ref{sec:5_semiDiscreteDiagrams}, look for local discrete solutions to the iterative method of the form:
\begin{equation} \label{localExplicitPlanarSolutions}
\Psi^n = e^{i\omega t_n}e^{i(Rk_1\theta_i+Rk_2\varphi_i)} (\Psi_h^n,\Psi_{\theta}^n,\Psi_{\varphi}^n)^{\mathrm{T}}.
\end{equation}

As previously done in the preceding subsection, to visualize the results we follow the same procedure to plot the dispersion and amplification diagrams of the inertia-gravity waves. However, in the fully explicit case, the angular frequency $\omega$, the imaginary part of the complex eigenvalues $\alpha \in \mathrm{sp}(A)$, is obtained as $\omega = \frac{\arg (\alpha)}{\Delta t}$ (see Appendix~\ref{sm:angularFrequExplicit} for a detailed explanation). Thus, for a given total wavenumber $\|k\|$ computed as in the semi-discrete case, the eigenvalues of $A$ are numerically approximated. The amplification diagrams now display the amplification factor $|\alpha|^{\frac{2}{\mathrm{CFL}}}$, which corresponds to the amplification at the normalized time $T_0=\frac{R \Delta \sigma}{\sqrt{gH}}$ (note that in this situation we have $\frac{T_0}{\Delta t}=\frac{2}{\mathrm{CFL}}$).

\begin{figure}[htbp]
    \centering
    \includegraphics[height=1.1\textwidth]{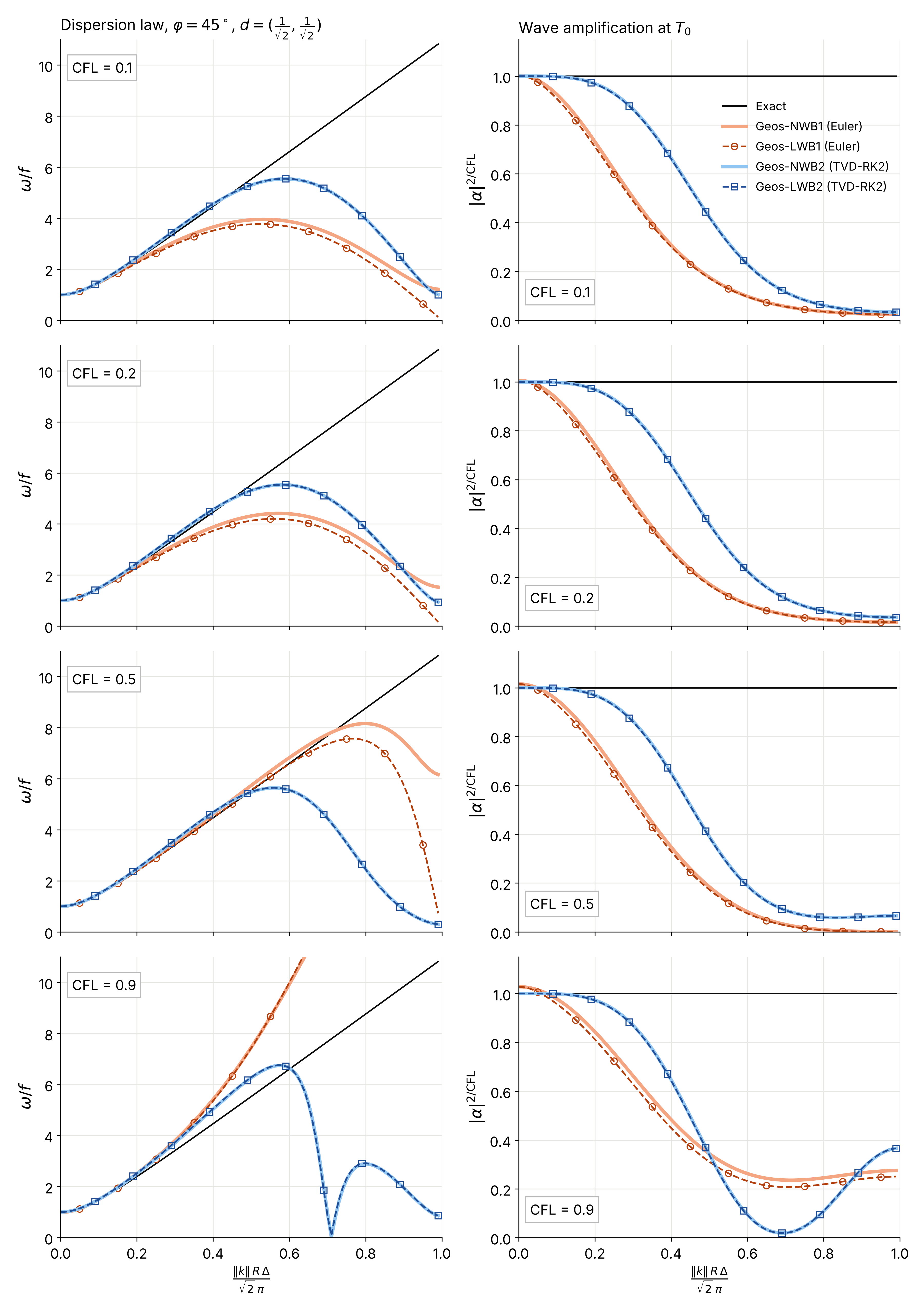}
    \caption{Dispersion and amplification diagrams of the inertia--gravity waves for the fully discrete schemes: first-order schemes (Geos-NWB1, Geos-LWB1) with the forward Euler integrator and second-order schemes (Geos-NWB2, Geos-LWB2) with the second-order TVD Runge--Kutta integrator. Left column: dispersion law at a fixed latitude $\varphi=45^{\circ}$ and direction of the wavenumber vector $d=(\frac{1}{\sqrt{2}}, \frac{1}{\sqrt{2}})$ for several CFL values. Right column: the corresponding wave amplification diagram at the normalized time $T_0$.\label{explicitRK}}
\end{figure}

Figure~\ref{explicitRK} shows these diagrams for the first-order schemes combined with the forward 
Euler integrator and for the second-order schemes combined with the TVD Runge-Kutta integrator. 
As in the semi-discrete case, the geostrophic reconstruction has a minor influence on the 
inertia--gravity branch for both orders. It can be observed that for lower CFL values ($\mathrm{CFL} \leq 0.2$), the second-order schemes exhibit a wider range of well-resolved wavenumbers, both for the non-well-balanced and the linearly well-balanced cases. However, at $\mathrm{CFL}=0.5$, the first-order schemes produce dispersion diagrams closer to the exact relation, although higher wavenumbers are decelerated and effectively filtered by all schemes. Additionally, for this $\mathrm{CFL}=0.5$ value, the Euler integrator greatly improves the dispersion relation for the first-order schemes compared to the semi-discrete case, despite some waves being marginally accelerated. For higher CFL values, such as $\mathrm{CFL}=0.9$, both integrators perform poorly at extreme wavenumbers, resulting in numerical instabilities; nonetheless, first-order schemes handle these cases somewhat better, though still resulting in overly accelerated waves. Regarding wave amplification, it is clear that second-order schemes exhibit less diffusion, but the range of wavenumbers for which the dispersion relation is not well captured is consistently filtered by the numerical schemes, except in the extreme case $\mathrm{CFL}=0.9$. Finally, it is evident that the first-order schemes combined with the Euler integrator at $\mathrm{CFL}=0.5$ deliver the best results in terms of dispersion relation.

Regarding the geostrophic mode, the time integrators have a negligible influence on its damping in the range of wavenumbers where it is well preserved: for $\frac{\|k\|R\Delta}{\sqrt{2}\pi}\leq 0.2$ and $\mathrm{CFL}\leq 0.9$, the e-folding times of the fully discrete schemes differ from those of the semi-discrete ones (Figure~\ref{GeostrophicMode}) by less than $3\times10^{-5}$ (relative difference) for the second-order schemes and $8\%$ for the first-order ones (see Appendix~\ref{sm:geoExplicit} for details). Hence, the conclusions drawn in Section~\ref{sec:5_semiDiscreteDiagrams} for the geostrophic mode also hold for the fully discrete schemes.

%

\section{Numerical tests} \label{sec:6}
In this section, we evaluate the dispersive properties of the numerical schemes by simulating specific Rossby and Poincaré waves. These tests are based on the theoretical framework developed by Paldor, De-Leon, and Shamir~\cite{Paldor2006,DeLeon2009,DeLeon2011,Paldor2013,Shamir2016}. Their work presents a non-harmonic theory of Rossby and Poincaré waves in a spherical channel, later extended to full, rapidly rotating spheres like Earth. In subsequent studies, the authors address this problem in the context of both baroclinic and barotropic oceans. These two regimes are characterized by the parameter $\alpha = \frac{gH}{(2\Omega R)^2}$, where values around $5 \times 10^{-4}$ correspond to baroclinic oceans, and values $\alpha \in [0.05, 0.1]$ correspond to barotropic oceans. Here, we focus on the barotropic case, fixing $\alpha=0.05$ throughout this section. The key idea of this non-harmonic theory is to seek zonally propagating solutions of~(\ref{2DLinearRtotatingSWESphereDefinitive}) whose amplitude varies only with latitude.  In other words, rather than searching for planar traveling waves as in~(\ref{planarTravelingWaves}), we impose solutions of the form:
\vspace{-0.5em}
{\small
\begin{equation} \label{SemiArmonicosWaves}
h=\widetilde{h}(\varphi)\,e^{i(k\theta-\omega t)}, \quad u_{\theta}=\widetilde{u_{\theta}}(\varphi)\,e^{i(k\theta-\omega t)}, \quad u_{\varphi}=\widetilde{u_{\varphi}}(\varphi)\,e^{i(k\theta-\omega t)},
\end{equation}
\vspace{-1.5em}
}

\noindent where $k$ is the zonal wavenumber and $\omega$ is the angular frequency. Doing so, and defining $\widetilde{V} := i \frac{\widetilde{u_{\varphi}}}{k}$, one obtains the eigenvalue system~(\ref{eigenvalueSystem}) (see~\cite{Paldor2013,Shamir2016} for details). Algebraic manipulations of these equations lead to a time-independent Schrödinger-like equation of the form:
\vspace{-1em}
{\small
\begin{equation} \label{schrodingerEquation}
\alpha \frac{d^2 \psi}{d \varphi^2} + \left[ k^2 C^2 - \frac{\alpha}{C} - U(\varphi) \right] \psi = 0,
\end{equation}
\vspace{-1em}
}

\noindent where $E = k^2 C^2 - \frac{\alpha}{C}$ and $U(\varphi)$ represent the energy and potential of the Schrödinger equation, respectively, and $C = \frac{\omega}{k}$ is the zonal phase speed (more details about the potential $U$ are included in Appendix~\ref{sm:nonHarmonics}). Equation~(\ref{schrodingerEquation}) is written in dimensionless form, using $R$, $(2\Omega)^{-1}$, and $H$ as length, time, and height scales, respectively; hence, $\omega$ and $C$ are measured in units of $2\Omega$. The unknown $\psi(\varphi)$ is a rescaled meridional amplitude of the wave whose definition depends on the type of wave, in order to avoid singular denominators~\cite{Paldor2013}: for Rossby waves it is related to the amplitude $\widetilde{V}$, whereas for Poincaré waves it is related to the height amplitude $\widetilde{h}$, namely,
\begin{equation} \label{psiDefinition}
\psi(\varphi)=
\begin{cases}
\widetilde{V}(\varphi)\cos\varphi \sqrt{\dfrac{C\cos\varphi}{\alpha-C^2\cos^2\varphi}} & \text{(Rossby waves)},\\[2ex]
\widetilde{h}(\varphi)\sqrt{\dfrac{\alpha\, C\cos\varphi}{\omega^2-\sin^2\varphi}} & \text{(Poincaré waves)}.
\end{cases}
\end{equation}

By imposing Dirichlet boundary conditions $\psi(\pm \tfrac{\pi}{2})=0$, regularity at the poles is guaranteed, and thus equation~\eqref{schrodingerEquation} admits infinitely many discrete energy levels $E_n$ with corresponding eigenfunctions $\psi_n$, where $n>0$ denotes the meridional mode (analogous to the meridional wavenumber index in the planar harmonic theory).

Particularly, for a given zonal wavenumber $k>0$, equation~(\ref{schrodingerEquation}) admits the energy levels sequence $E_n=\alpha (n+2\delta)^2$, where $2\delta = \frac{1}{2}+(\frac{1}{4}+k^2)^{\frac{1}{2}}$. Each energy level yields three phase speeds:
\vspace{-0.5em}
{\small
\begin{align}
&\text{(Rossby)} \quad C_n = -\frac{\alpha}{E_n}, \quad \quad \quad \text{(Poincaré)} \quad C_n = \pm \frac{\sqrt{E_n}}{k}, \label{phaseSpeeds}
\end{align}
}

\noindent which agree with the fact that Rossby waves propagate only westward, whereas Poincaré waves can travel in either direction. The associated sequence of eigenfunctions $\psi_n$ determines the meridional structure of the amplitude of each mode $(n,k)$ and is expressed as:
\vspace{-0.5em}
{
\begin{equation} \label{eigenFunctions}
\psi_n(\varphi) = A \cos^{2\delta}(\varphi) \, P_n^{2\delta}(\sin \varphi),
\end{equation}
\vspace{-1.5em}

}
\noindent where the amplitude is set to $A = 1 \times 10^{-8}$ for consistency with the linearization, and $P_n^{2\delta}(\mu)$ denotes the $n$-th Gegenbauer polynomial of order $2\delta$.

\subsection{Simulation of non-harmonic traveling waves} \label{sec:6.1}
This section is devoted to testing the capability of the numerical schemes developed in this work to simulate zonally propagating non-harmonic traveling waves over the entire sphere. In order to analyze the numerical dispersion diagrams associated with these types of waves, we measure the propagation speeds obtained from the numerical simulations and compare them with 
the exact dispersion relation of the linearized system, computed by solving the eigenvalue problem~(\ref{eigenvalueSystem}) with a Chebyshev collocation method~\cite{Trefethen2000}.
To define the initial conditions, we first select a wave mode $(n,k)$ and compute one of the phase speeds from~(\ref{phaseSpeeds}), along with the corresponding eigenfunction $\psi_n$ given by~(\ref{eigenFunctions}). Then, the amplitude functions $\widetilde{h^n}(\varphi)$, $\widetilde{u_{\theta}^n}(\varphi)$, and $\widetilde{V^n}(\varphi)$ are recovered from different expressions, depending on whether we aim to simulate Rossby or Poincaré waves. Once these latitude-dependent amplitudes are computed, and after recovering $\widetilde{u_{\varphi}^{n}} = \frac{k}{i} \widetilde{V^n}$, the initial conditions are set as the real part of~(\ref{SemiArmonicosWaves}).
%
To test the ability of the four developed numerical schemes (Geos-LWB1, Geos-NWB1, Geos-LWB2, Geos-NWB2), a parallel GPU implementation has been implemented to accelerate computations and reduce the overall computational cost. The phase speed of each simulated mode is measured by projecting the numerical solution onto
the exact eigenfunction of the mode $(n,k)$, following the standard normal-mode decomposition technique
used in atmospheric dynamics~\cite{Kasahara1976,Zagar2015}. Specifically, at each saved snapshot the
zonal Fourier component of wavenumber $k$ of the solution is projected, using the energy inner product,
onto the eigenfunction obtained from~(\ref{eigenvalueSystem}) with the Chebyshev collocation method, and
the frequency $\omega$ is obtained by a least-squares fit of the phase of this projection over all saved
snapshots.

\subsubsection{Simulation of Poincaré waves} \label{sec:6_Poincare}
For Poincaré waves, we focus on reproducing and measuring eastward-propagating waves (analogous patterns are observed if their westward-propagating counterparts are examined). The initial condition is defined as follows. Given a mode $(n,k)$, the corresponding phase speed is computed as $C_n=\frac{\sqrt{E_n}}{k}$. Then, the latitude-dependent amplitudes for the initial condition are defined as:
\begin{equation} \label{CiniPoincare}
\begin{cases}
\widetilde{h^n}(\varphi)=\sqrt{\frac{2\Omega R^2 H |W_1|}{g}}\, \psi_n(\varphi), \\
\widetilde{V^n}(\varphi) = \frac{\sqrt{2\Omega g H |W_1|}}{W_1 \cos \varphi}\bigg[\frac{d\psi_n}{d\varphi}+\tan \varphi \big(\frac{1}{2}-\frac{2\Omega}{W_2}+\frac{2\Omega}{C_n} \big)\psi_n(\varphi) \bigg], \\
\widetilde{u_{\theta}^n}(\varphi)=\frac{2\Omega \sin \varphi}{C_n}\widetilde{V^n}(\varphi)+\frac{g}{C_n R \cos \varphi}\widetilde{h^n}(\varphi),
\end{cases}
\end{equation}
\noindent where {\small $W_1(\varphi)=\frac{\omega^2-(2\Omega\sin \varphi)^2}{C_n \cos\varphi}, \,  W_{2} (\varphi)=\frac{\omega^2-(2\Omega\sin \varphi)^2}{2\Omega \cos^2(\varphi)}$}.

We have performed simulations for wave modes $(n,k)$ with $n\in\{2,5,9\}$ and $k\in\{1,2,\ldots,20\}$, amounting to a total of 60 simulated wave modes, each of them with the four numerical schemes. The computational domain in decimal degrees is $[-180^{\circ},180^{\circ}] \times [-88^{\circ},88^{\circ}]$, avoiding the singularities at the poles. Boundary conditions are prescribed as wall boundaries at the northern and southern edges, while periodic boundary conditions are applied at the eastern and western limits. A uniform structured grid is used, with spatial resolution $\Delta \theta = 0.1^{\circ}$ and $\Delta \varphi = 0.5^{\circ}$. The total simulation time is set to $T = 2{,}500\,\text{s}$, with the CFL number fixed at 0.5, and the solution is saved every $500$\,s. For the mode $(n,k)=(2,1)$, $\omega^2<(2\Omega)^2$ and the function $W_1$ in~(\ref{CiniPoincare}) vanishes inside the domain, so that the exact eigenfunction is used as initial condition instead.

\begin{figure}[htbp]
    \centering
    \includegraphics[height=.75\textwidth]{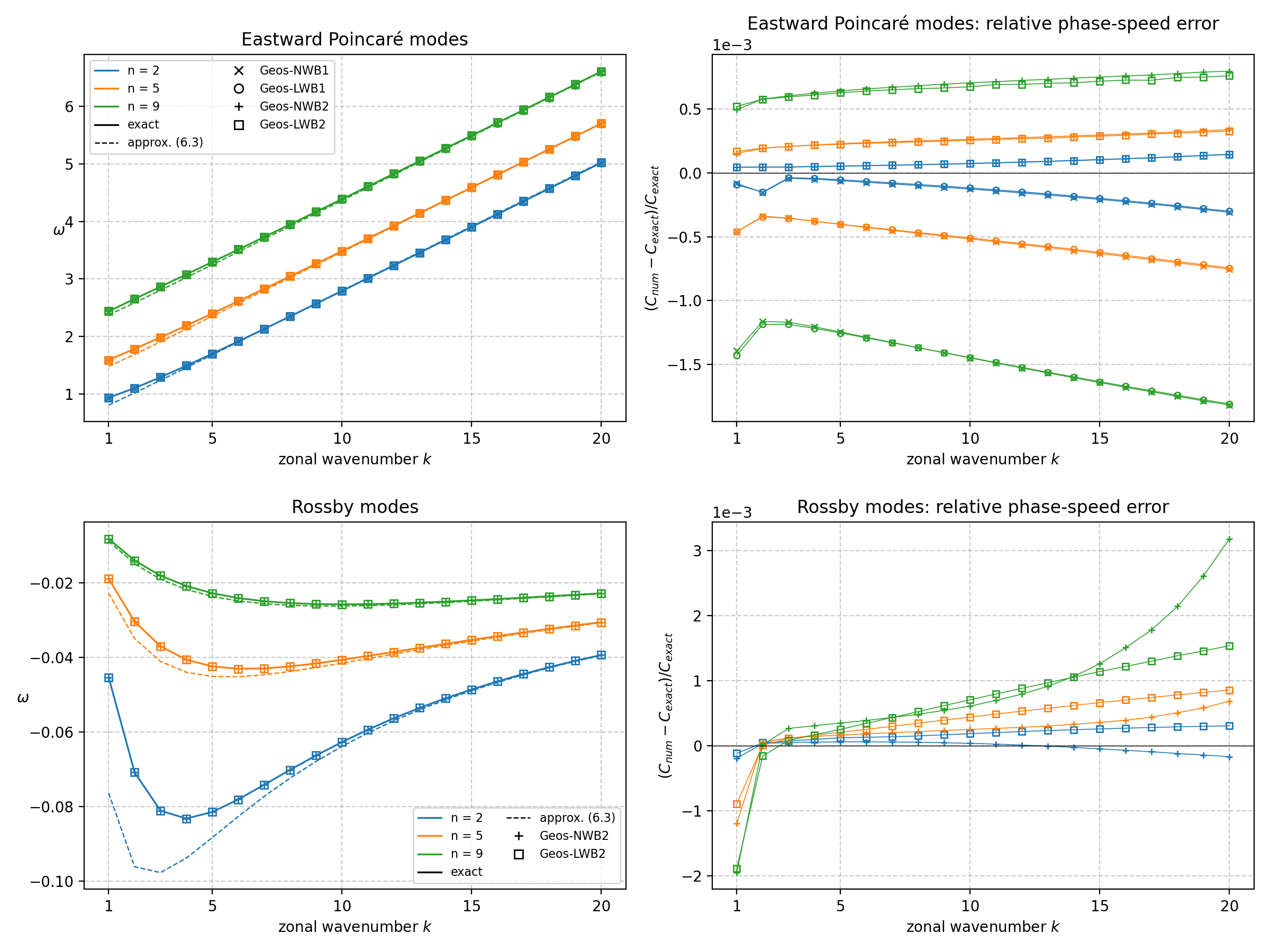}
    \caption{Top: exact (solid lines) and approximate (dashed lines) dispersion relations $\omega=Ck$ of the eastward Poincaré modes for $n=2,5,9$ and $k=1,\ldots,20$, together with the phase speeds measured in the simulations with the four schemes (symbols). Bottom: same for the Rossby modes, using the second-order schemes Geos-NWB2 (crosses) and Geos-LWB2 (squares). Right panels: relative errors of the measured phase speeds with respect to the exact ones. \label{dispersionModes}}
\end{figure}

Figure~\ref{dispersionModes} (top) displays the dispersion relation for the set of simulated modes, together with the exact dispersion relation, obtained by solving the eigenvalue problem~(\ref{eigenvalueSystem}) with the Chebyshev collocation method as in~\cite{Trefethen2000}. The four schemes reproduce the exact phase speeds accurately: the relative errors are below $2\times10^{-3}$ for the first-order schemes, which slightly decelerate the waves, and below $10^{-3}$ for the second-order ones, which slightly accelerate them (the relative errors range from $-1.8\times10^{-3}$ to $-4\times10^{-5}$ and from $4\times10^{-5}$ to $8\times10^{-4}$, respectively, and increase with $n$ and $k$).
As anticipated by the analysis of Section~\ref{sec:5} (Figures~\ref{SemiDiscreteGraphs} and~\ref{explicitRK}), the geostrophic reconstruction has a negligible effect on these fast, unbalanced waves: the phase speeds obtained with the linearly well-balanced schemes and their non-well-balanced counterparts differ by less than $5\times10^{-5}$ (relative difference).


\subsubsection{Simulation of Rossby waves} \label{sec:6_Rossby}
For low-frequency Rossby waves, given a mode $(n,k)$, the corresponding phase velocity is computed as $C_n = -\frac{\alpha}{E_n}$. Then, the latitude-dependent amplitudes of the initial condition are defined as:
{\small
\begin{equation} \label{CiniRossby}
\begin{cases}
\widetilde{h^n}(\varphi)=\frac{\sqrt{2\Omega R^2 H^2 |K_{-}|}}{K_{-}}\bigg[\frac{d\psi_n}{d\varphi}+\tan \varphi\big(\frac{K_{+}}{2K_{-}}-\frac{2\Omega}{C_n} \big)\psi_n(\varphi) \bigg], \\[0.5em]
\widetilde{V^n}(\varphi) = \frac{\sqrt{2\Omega|K_{-}|}}{\cos \varphi} \psi_n(\varphi), \\[0.5em]
\widetilde{u_{\theta}^n}(\varphi)=\frac{2\Omega \sin \varphi}{C_n}\widetilde{V^n}(\varphi)+\frac{g}{C_n R \cos \varphi}\widetilde{h^n}(\varphi),
\end{cases}
\end{equation}
}

\noindent where {\small$ K_{\pm}(\varphi)=\frac{gH\pm (C_n R \cos \varphi)^2}{C_n \cos \varphi}$}.
As in the Poincaré scenario, simulations for wave modes $(n,k)$ with $n\in\{2,5,9\}$ and $k\in\{1,2,\dots,20\}$ are also performed, in this case with the second-order schemes Geos-NWB2 and Geos-LWB2. The same domain, boundary conditions and CFL number are employed for this second set of simulations. However, a finer meridional resolution, $\Delta\theta=\Delta\varphi=0.25^{\circ}$, is used, since Rossby modes with large $n$ and $k$ have a short meridional scale (they are confined to low latitudes, with $n$ zeros in that region) and, since Rossby waves propagate much more slowly than Poincaré waves, the total simulation time is extended to $T=500{,}000$\,s, saving the solution every $100{,}000$\,s.

When measuring the propagation speed in the numerical simulations, it becomes crucial to employ the second-order schemes, as these are the sole schemes capable of preserving the initial structure of the Rossby modes over such a long simulation time. Figure~\ref{dispersionModes} (bottom) displays the measured phase speeds together with the exact dispersion relation (solid lines) and the approximate one (dashed lines), obtained by neglecting the terms $\alpha U_2(\varphi)$ and $\alpha W_2(\varphi)$ in the definition of the potential $U(\varphi)$ in~(\ref{schrodingerEquation}); according to the non-harmonic theory, the latter approaches the exact dispersion relation as $n^2\to\infty$~\cite{Paldor2013}.

Since the numerical schemes solve the full linearized system~(\ref{eigenvalueSystem}), the phase speeds obtained numerically should be compared against the exact dispersion relation (solid line); the approximate relation is only shown for reference, as it departs significantly from the exact one for small $n$ and $k$ (by $68\%$ for $(n,k)=(2,1)$). Both second-order schemes reproduce the exact dispersion relation accurately: the relative errors of the phase speeds are below $2\times10^{-3}$ for Geos-LWB2 and below $3.2\times10^{-3}$ for Geos-NWB2. For $n=2$ and $n=5$, the phase speeds obtained with both schemes differ by less than $5\times10^{-4}$ (relative difference), while for $n=9$ and large $k$, the modes with the shortest meridional scale, Geos-NWB2 deviates more from the exact phase speed than Geos-LWB2 (relative errors of $3.2\times10^{-3}$ and $1.5\times10^{-3}$ for $k=20$, respectively). The main difference between both schemes lies in the numerical damping, as shown in the following Section~\ref{sec:6_LongRossby}.

\subsubsection{Long-lasting Rossby waves simulation} \label{sec:6_LongRossby}
\begin{figure}[htbp]
    \centering
    \includegraphics[height=.85\textwidth]{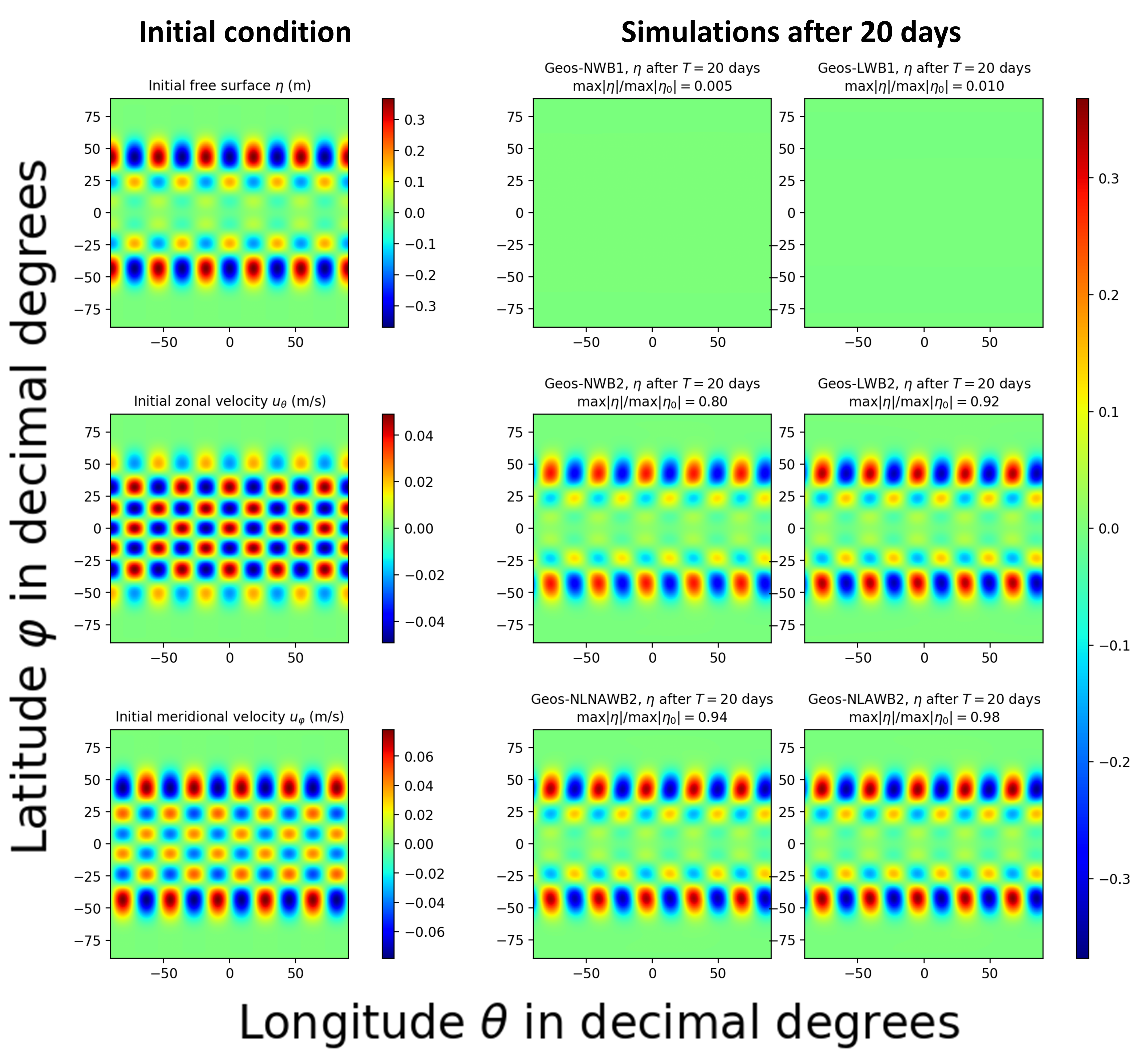}
    \caption{Left column: initial condition for the Rossby mode $(n,k)=(5,10)$. Top: free surface $\eta$ (m). Middle: zonal velocity $u_\theta$ (m/s). Bottom: meridional velocity $u_\varphi$ (m/s). Right columns: free surface after $T=20$ days of simulation with the first-order schemes (top), the second-order linear schemes (middle), and the second-order schemes designed for the nonlinear system presented in~\cite{GonzalezPino2026} (bottom). All free-surface plots share the same color scale, that of the initial condition, and the ratio $\max|\eta|/\max|\eta_0|$ between the maximum free-surface amplitude after 20 days and the initial one is indicated above each panel.\label{RossbyT20d}}
\end{figure}

The objective of this test is to assess how the linearly well-balanced property enables the long-term preservation of the Rossby wave structure. Rossby modes are inherently close to geostrophic equilibrium, as they are primarily governed by the inertial forces arising from Earth's rotation. For this numerical experiment, the Rossby mode with $n=5$ and $k=10$ is selected. The computational domain, given in decimal degrees, is $[-90^{\circ}, 90^{\circ}] \times [-88^{\circ}, 88^{\circ}]$, where the singularities at the poles have been excluded. Wall boundary conditions are imposed on the northern and southern edges, while periodic boundary conditions are applied to the eastern and western boundaries. In this case, the longitudinal extent does not span the entire globe but is instead restricted to a domain where the periodicity of the solution is guaranteed. A uniform structured grid with spatial resolutions $\Delta \theta = \Delta \varphi = 0.5^{\circ}$ is used. The simulation is carried out for a total time of $T = 20$\,days, using a fixed CFL number of 0.5. The left column of Figure~\ref{RossbyT20d} displays the initial condition for the height and velocity fields. All four numerical schemes are used to perform this long-duration simulation. 

The results for the height field after 20 days of integration are shown in the right columns of Figure~\ref{RossbyT20d}, where the ratio $\max|\eta|/\max|\eta_0|$ is indicated above each panel. It can be observed that first-order schemes (Fig.~\ref{RossbyT20d}, top right) introduce significant diffusion, preventing them from preserving the propagation of the initial condition over long simulation times: after 20 days, the maximum amplitude of the free surface is reduced to less than $1\%$ of its initial value. In contrast, second-order schemes (Fig.~\ref{RossbyT20d} middle right) are capable of maintaining the initial wave structure over extended periods. In particular, the linearly well-balanced scheme Geos-LWB2 exhibits the least diffusion across all eddies, preserving the geostrophic structure more effectively than its non-well-balanced counterpart. Specifically, Geos-LWB2 retains $92\%$ of the initial amplitude after 20 days, whereas Geos-NWB2 retains $80\%$.

Additionally, Figure~\ref{RossbyT20d} (bottom right) shows the same test performed with the second-order schemes introduced in~\cite{GonzalezPino2026} for the nonlinear system~(\ref{2DRotatingSWESphere}), namely Geos-NLNAWB2 (nonlinear, non-asymptotic) and Geos-NLAWB2 (nonlinear, asymptotic). The results are very similar to those of Geos-NWB2 and Geos-LWB2, indicating that the linear and nonlinear schemes share the same behavior; Geos-NLAWB2 retains $98\%$ of the initial amplitude, versus $94\%$ for Geos-NLNAWB2.

\subsection{Simulation of real meteotsunami event in the Adriatic Sea} \label{sec:6.2}

Having analyzed the dispersive properties of the proposed numerical schemes and established their relationship with the corresponding nonlinear schemes, we conclude this section by assessing the ability of the nonlinear code Geos-NLAWB2 to simulate a real meteotsunami event. The simulation uses modeled atmospheric forcing and realistic topobathymetric data.

We consider the well-documented meteotsunami event of 25--26 June 2014 in the Adriatic Sea. During this period, an exceptional sequence of meteotsunamis affected several locations along the Croatian coast, producing large sea-level oscillations in Vela Luka and Stari Grad. 
The maximum peak-to-trough wave heights reported were approximately 3~m and 1~m, respectively \cite{Sepic2016}. These values correspond to sea-level amplitudes of approximately 1.5~m and 0.5~m. In Vela Luka, for instance, the sea level reportedly rose to about $+1.5$~m and subsequently fell to about $-1.5$~m within approximately 10~min \cite{Sepic2015}.

The event was triggered by a train of atmospheric gravity waves that propagated from the Tyrrhenian Sea across the Adriatic. These disturbances produced rapid variations in atmospheric pressure of up to 2.4~hPa in 5~min. Their propagation speeds were close to the local shallow-water wave celerity, creating favorable conditions for Proudman resonance \cite{Denamiel2019a, Denamiel2019b}. 
We selected this event because it was one of  the strongest meteotsunami episodes in the Adriatic Sea in recent decades and was part of the first documented sequence of meteotsunamis to affect several Mediterranean and Black Sea countries \cite{Sepic2015}. Furthermore, its atmospheric forcing has been characterized in detail using barograph measurements and sub-kilometer atmospheric simulations \cite{Horvath2018}, and the event has already been considered in previous studies of meteotsunami modeling in the Adriatic \cite{Denamiel2019b}. 
Consequently, high-resolution atmospheric pressure fields and topobathymetric data are available for this case. The purpose of the present test is not to provide a quantitative validation of the model, but rather to demonstrate that Geos-NLAWB2 can be applied to a realistic configuration involving atmospheric pressure forcing, realistic topobathymetry, and wetting and drying fronts.


Because a high-resolution barograph network was not available in the Adriatic region, the atmospheric forcing is obtained from numerical simulations using the Weather Research and Forecasting (WRF) model \cite{Skamarock2005}. The atmospheric fields were first simulated on a 3~km grid, with hourly output, using ERA-Interim (ERAI) reanalyses as forcing. Subsequently, they were downscaled to a 1~km grid with a temporal resolution of 1~min. The resulting atmospheric pressure fields were processed using a 2-hour Kaiser--Bessel high-pass filter to isolate the high-frequency oscillations characteristic of meteotsunamis. This filtering procedure has been shown to effectively identify meteotsunamigenic atmospheric disturbances \cite{Denamiel2019b}.

\begin{figure}[htbp]
    \centering
    \includegraphics[height=0.7\textwidth]{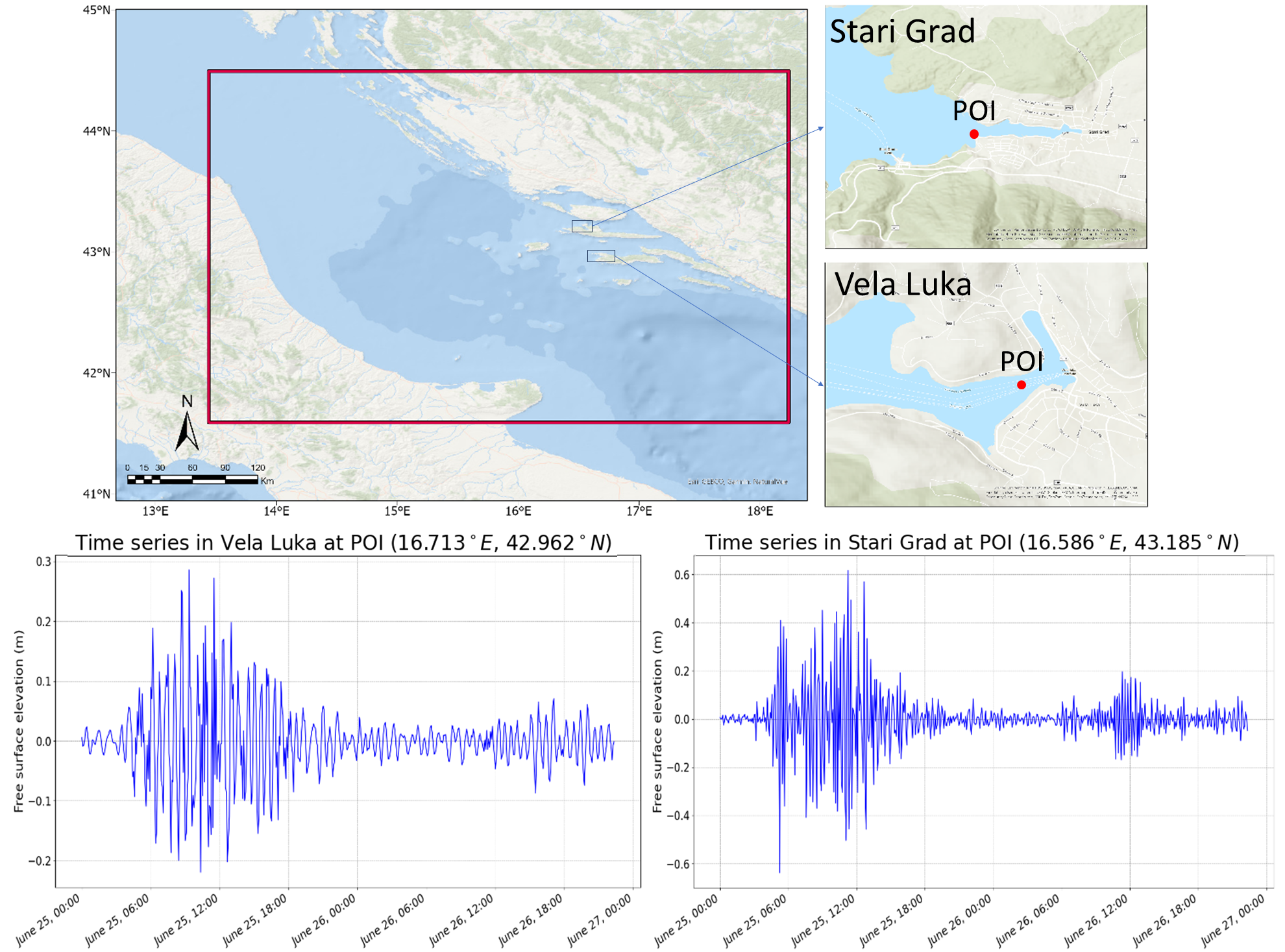}
    \caption{Top: the red rectangle indicates the boundaries of the area covered by the 250\,m resolution grid. Bottom: 5\,min time series extracted at the selected points of interest (red) for the June 25 and 26 meteotsunami event. Left: Vela Luka. Right: Stari Grad. \label{Mt_TimeSeries}}
\end{figure}

The topobathymetric data were obtained from EMODnet and EURODEM and cover the entire Adriatic Sea, including its islands and surrounding land areas. The original data, provided as a point cloud with a resolution of up to 10~m near the coast, were interpolated onto a structured grid with a spatial resolution of 250~m. The computational domain is shown in the upper-left panel of Figure~\ref{Mt_TimeSeries}. The WRF--ERAI atmospheric pressure fields, originally available at a 1~km resolution, were also interpolated onto this grid. The resulting pressure data set consists of 3,600 snapshots at 1-min intervals, covering a 60-hour period from 24 June at 12:00 UTC. The first 12 hours are used as a spin-up period.

The simulation is performed using the second-order numerical scheme Geos-NLAWB2, with a constant Manning bottom friction coefficient of $M = 0.025$\,sm$^{-1/3}$. The computational domain covers the region $[13.44^{\circ}, 18.24^{\circ}]\times [41.59^{\circ}, 44.50^{\circ}]$ in the WGS84 geographic reference system (EPSG: 4326). The grid comprises $2,072 \times 1,256 = 2{,}602{,}432$ volumes, and the simulation is run for 60\,h. A wet-dry technique has also been applied to the reconstruction operators following the method described in~\cite{Gallardo2008}. 

The bottom panels of Figure~\ref{Mt_TimeSeries} show the simulated sea-level time series at the two locations most strongly affected by the event: Vela Luka (left) and Stari Grad (right). The maximum simulated sea-level oscillations are nearly 0.3~m at Stari Grad and exceed 0.6~m at Vela Luka. No instrumental sea-level records are available at these locations for the 2014 event, as the high-resolution tide gauges currently operating there had not yet been deployed. The maximum amplitudes reported in \cite{Sepic2016}---approximately 0.5~m at Stari Grad and up to 1.5~m within the harbor of Vela Luka---were estimated from eyewitness reports. Thus, the comparison with these values is necessarily qualitative. The simulation identifies Vela Luka and Stari Grad as the locations most strongly affected by the event and reproduces the order of magnitude of the reported oscillations, although the simulated amplitudes are lower.

Several factors may account for this underestimation. First, the complex geomorphology of the Croatian coast requires spatial resolutions of at least 20~m to accurately represent harbor geometry and associated resonances \cite{Denamiel2019b}; the 250~m grid used here cannot fully resolve these features. Second, the selected points of interest are not located in the innermost parts of the bays, where harbor resonance may lead to the largest sea-level oscillations. Finally, additional forcing mechanisms, such as wind and tidal effects, are not included in the present simulation, although they may significantly influence the resulting meteotsunami amplitudes.



%
%
\section{Conclusions}   \label{sec:conclusions}

In this work, we have developed first- and second-order finite-volume schemes for the two-dimensional linearized rotating shallow water equations in spherical coordinates. High-order spatial accuracy is achieved through reconstruction operators, including linearly well-balanced reconstructions specifically designed to preserve the geos\-trophic equilibrium in spherical coordinates. 
The dispersive properties of both semi-discrete and fully discrete formulations have been analyzed using two complementary approaches: (i) a local analysis based on planar traveling wave solutions, and (ii) simulating non-harmonic representations of high-frequency Poincaré and low-frequency Rossby modes in the sphere.

The local analysis shows good agreement with the exact dispersion relation in the low-wavenumber regime, whereas wave speeds tend to be underestimated at higher wavenumbers. The accuracy of the dispersion properties is also strongly influenced by the choice of CFL number.

A central finding of this study is that linearly well-balanced geostrophic reconstructions do not significantly improve the dispersive properties of the schemes, which are essentially determined by their spatial and temporal discretization. In particular, the dispersion and amplification diagrams of the inertia--gravity waves obtained with the linearly well-balanced schemes are almost identical to those of their non-well-balanced counterparts. Similarly, all schemes reproduce the phase speeds of the non-harmonic Poincar\'e and Rossby modes simulated on the sphere with comparable accuracy, with relative errors of the order of $10^{-3}$.

The main benefit of the geostrophic reconstructions is instead found in their effect on the numerical damping of slow, near-geostrophic motions. At long wavelengths, the damping of the geostrophic mode is reduced by more than one order of magnitude for the first-order schemes and by a factor of approximately two for the second-order schemes. These results highlight the importance of preserving geostrophic equilibrium, even through relatively simple local reconstructions, in long-lasting simulations of large-scale geophysical flows.


As a proof of concept, we have also simulated the 25--26 June 2014 meteotsunami event in the Adriatic Sea using modeled atmospheric pressure fields and realistic topobathymetric data. The simulation identifies Vela Luka and Stari Grad as the locations most strongly affected by the event and reproduces the order of magnitude of the reported sea-level oscillations. Although the simulated amplitudes are lower than those estimated from eyewitness reports, this test demonstrates the applicability of Geos-NLAWB2 to realistic configurations involving atmospheric forcing, complex topobathymetry, and wetting and drying. The simulation is not intended as a quantitative validation or a predictive assessment of the event, but rather as a demonstration of the capabilities of the proposed nonlinear scheme in a realistic geophysical setting.

This study complements the work of \cite{GonzalezPino2026}, in which second- and third-order asymptotically well-balanced finite-volume schemes were developed for the RNLSWE on the sphere. 
In particular, the present work provides a detailed analysis of the linear dispersion and amplification properties of the first- and second-order linearly well-balanced schemes, including the second-order schemes introduced in that study. Taken together, these results contribute to a better understanding of the role of geostrophic well-balancing in the numerical simulation of rotating shallow water flows.

The insights gained in this work provide a basis for further developments, including extensions to more complex geophysical models, such as multilayer or non-hydrostatic systems, and the design of efficient, well-balanced numerical methods for large-scale geophysical simulations.

\section*{Acknowledgments}
We would like to acknowledge Dr. Cléa Lumina Denamiel (Ruđer Bošković Institute, Zagreb) for generously providing the high-resolution atmospheric pressure dataset (WRF-ERAI) and the topobathymetric data (EMODnet/EURODEM) used in the Adriatic event simulation, as well as her valuable expertise and advice regarding meteotsunami simulations.


\appendix
\section*{Supplementary material}
\section{Matrix expressions in the systems of ODEs} \label{sm:matrices}
Here, we detail the expressions of the matrices $M_1$ and $M_2$ used in the semi-discrete numerical scheme~(\ref{localLinearSystemSemiDiscrete}) and in the iteration matrix $A$ of the fully discrete scheme. For the second-order schemes, these matrices are too large to be displayed in full. Therefore, we denote the entries of each matrix as $M_1 = (m_{ij})$ and $M_2 = (\widetilde{m}_{ij})$ and provide their expressions entry-wise. These entries were verified using symbolic computation software.

\subsection{First-order non-well-balanced schemes}
\begingroup
\small
\begin{align*}
M_1 &= \left( \begin{array}{ccc}
    \frac{f R_d}{\sigma \Delta \theta R }\big( \cos(Rk_1\Delta \theta)-1 \big) & -\frac{i \sin (Rk_1 \Delta \theta)}{\Delta \theta R \sigma^2} & 0 \\ [1.5ex]
    -\frac{f^2 R_{d}^2}{\Delta\theta R}i \sin (Rk_1 \Delta\theta) & \frac{f R_d}{\sigma \Delta \theta R }\big( \cos(Rk_1\Delta \theta)-1 \big) & \frac{f}{2} \\ [1.5ex]
    0 & -\frac{f}{2} & \frac{f R_d}{\sigma \Delta \theta R }\big( \cos(Rk_1\Delta \theta)-1 \big)
\end{array} \right), \\[2ex]
M_2 &= \left( \begin{array}{ccc}
    \frac{f R_d}{\Delta \varphi R}\big(\cos(Rk_2 \Delta \varphi)-1 \big) & 0 & -\frac{i \sin (Rk_2 \Delta \varphi)}{\Delta \varphi R \sigma} \\ [1.5ex]
    0 & \frac{f R_d}{\Delta \varphi R}\big(\cos(Rk_2 \Delta \varphi)-1 \big) & \frac{f}{2}  \\ [1.5ex]
    -\frac{f^2 R_{d}^2 \sigma}{\Delta\varphi R}i \sin (Rk_2 \Delta\varphi) & -\frac{f}{2}  & \frac{f R_d}{\Delta \varphi R}\big(\cos(Rk_2 \Delta \varphi)-1 \big)
\end{array} \right).
\end{align*}
\endgroup

\subsection{First-order linearly well-balanced schemes}
\begingroup
\small
\begin{align*}
M_1 &= \left( \begin{array}{ccc}
    \frac{f R_d}{\sigma \Delta \theta R }\big( \cos(Rk_1\Delta \theta)-1 \big) & -\frac{i \sin (Rk_1 \Delta \theta)}{\Delta \theta R \sigma^2} & -\frac{i \sin (Rk_1 \Delta \theta)}{2\sigma R_d} \\ [1.5ex]
    -\frac{f^2 R_{d}^2}{\Delta\theta R}i \sin (Rk_1 \Delta\theta) & \frac{f R_d}{\sigma \Delta \theta R }\big( \cos(Rk_1\Delta \theta)-1 \big) & \frac{f}{2}+\frac{f}{2}(\cos (Rk_1\Delta\theta)-1)  \\ [1.5ex]
    0 & -\frac{f}{2} & \frac{f R_d}{\sigma \Delta \theta R }\big( \cos(Rk_1\Delta \theta)-1 \big)
\end{array} \right), \\[2ex]
M_2 &= \left( \begin{array}{ccc}
    \frac{f R_d}{\Delta \varphi R}\big(\cos(Rk_2 \Delta \varphi)-1 \big) & {\frac{i \sin (Rk_2 \Delta \varphi)}{2\sigma R_d}} & -\frac{i \sin (Rk_2 \Delta \varphi)}{\Delta \varphi R \sigma} \\ [1.5ex]
    0 & \frac{f R_d}{\Delta \varphi R}\big(\cos(Rk_2 \Delta \varphi)-1 \big) & \frac{f}{2}  \\ [1.5ex]
    -\frac{f^2 R_{d}^2 \sigma}{\Delta\varphi R}i \sin (Rk_2 \Delta\varphi) & -\frac{f}{2}-\frac{f}{2}(\cos (Rk_2\Delta\varphi)-1)  & \frac{f R_d}{\Delta \varphi R}\big(\cos(Rk_2 \Delta \varphi)-1 \big)
\end{array} \right).
\end{align*}
\endgroup

\subsection{Second-order non-well-balanced schemes}
The entries are given by:
\begin{equation}
\begin{cases}
    m_{11}=m_{22}=m_{33}=\frac{f R_d\big(8 \cos(Rk_1 \Delta \theta)-2\cos(2Rk_1 \Delta\theta) -6\big)}{8\sigma \Delta \theta R},\\[1.5ex]
    m_{12}=\frac{2 i \sin(2Rk_1\Delta\theta)-12 i \sin(Rk_1\Delta\theta) }{8\Delta \theta R \sigma^2},\\[1.5ex]
    m_{13}=0, \quad m_{21}=\frac{f^2 R_{d}^2\big(-12 i \sin(Rk_1\Delta\theta)+2 i \sin(2Rk_1\Delta\theta) \big)}{8 \Delta \theta R},\\[1.5ex]
    m_{23}=\frac{f}{2}, \quad m_{31}=0, \quad m_{32}=-\frac{f}{2}.
\end{cases}
\end{equation}

\begin{equation}
\begin{cases}
    \widetilde{m}_{11}=\widetilde{m}_{22}=\widetilde{m}_{33}=\frac{f R_d\big(8 \cos(Rk_2 \Delta \varphi)-2\cos(2Rk_2\Delta\varphi)-6 \big)}{8 \Delta \varphi R},\\[1.5ex]
    \widetilde{m}_{12}=0, \quad \widetilde{m}_{13}=\frac{2 i \sin(2Rk_2\Delta\varphi)-12 i \sin(Rk_2\Delta\varphi) }{8\Delta \varphi R \sigma},\\[1.5ex]
    \widetilde{m}_{21}=0, \quad \widetilde{m}_{23}=\frac{f}{2}, \\[1.5ex]
    \widetilde{m}_{31}=\frac{f^2 R_{d}^2 \sigma\big(2 i \sin(2Rk_2\Delta\varphi)-12 i \sin(Rk_2\Delta\varphi) \big)}{8 \Delta\varphi R}, \\[1.5ex]
    \widetilde{m}_{32}=-\frac{f}{2}.
\end{cases}
\end{equation}

\subsection{Second-order linearly well-balanced schemes}
Entries are given by:
\begin{equation}
\begin{cases}
    m_{11} = m_{22} = m_{33} = \frac{f R_d\big(8 \cos (Rk_1 \Delta \theta)-2\cos(2Rk_1 \Delta\theta) -6\big)}{8\sigma \Delta \theta R},\\[1.5ex]
    m_{12}=\frac{2 i \sin(2Rk_1\Delta\theta)-12 i \sin(Rk_1\Delta\theta) }{8\Delta \theta R \sigma^2}, \\[1.5ex]
    m_{13}=\frac{-4 i \sin(Rk_1\Delta\theta)+2 i \sin(2Rk_1\Delta\theta) }{32 \sigma R_d}, \\[1.5ex]
    m_{21}=\frac{f^2 R_{d}^2\big(-12 i \sin(Rk_1\Delta\theta)+2 i \sin(2Rk_1\Delta\theta) \big)}{8 \Delta \theta R},\\[1.5ex]
    m_{23}=\frac{f}{2}-\frac{f\big(2\cos(2Rk_1\Delta\theta)-2 \big)}{32}, \quad m_{31}=0, \quad m_{32}=-\frac{f}{2}.
\end{cases}
\end{equation}

\begin{equation}
\begin{cases}
    \widetilde{m}_{11}=\widetilde{m}_{22}=\widetilde{m}_{33}=\frac{f R_d\big(8 \cos(Rk_2 \Delta \varphi)-2\cos(2Rk_2\Delta\varphi)-6 \big)}{8 \Delta \varphi R}, \\[1.5ex]
    \widetilde{m}_{12}=\frac{-2 i \sin(2Rk_2\Delta\varphi)+4 i \sin(Rk_2\Delta\varphi) }{32 \sigma R_d},\\[1.5ex]
    \widetilde{m}_{13}=\frac{2 i \sin(2Rk_2\Delta\varphi)-12 i \sin(Rk_2\Delta\varphi) }{8\Delta \varphi R \sigma},\\[1.5ex]
    \widetilde{m}_{21}=0, \quad \widetilde{m}_{23}=\frac{f}{2}, \\[1.5ex]
    \widetilde{m}_{31}=\frac{f^2 R_{d}^2 \sigma\big(2 i \sin(2Rk_2\Delta\varphi)-12 i \sin(Rk_2\Delta\varphi) \big)}{8 \Delta\varphi R}, \\[1.5ex]
    \widetilde{m}_{32}=-\frac{f}{2}+\frac{f\big(2\cos(2Rk_2\Delta\varphi)-2 \big)}{32}.
\end{cases}
\end{equation}

\section{Strategy to visualize dispersion and amplification diagrams for the semi-discrete schemes} \label{sm:semiDiscrete}
{Given a pair of wavenumbers $k_1, k_2 \geq 0$, the matrix $M$ of the linear system of ODEs~(\ref{localLinearSystemSemiDiscrete}) is complex. Its entries coupling $h$ with $Q_\theta$ and $Q_\varphi$ (pressure gradient, divergence, and the geostrophic corrections of the reconstruction) are purely imaginary, whereas the remaining ones (numerical dissipation and Coriolis terms) are real. Therefore, the change of variables $Q \to iQ$, i.e., $\tilde{\Psi}=S\Psi$ with $S=\mathrm{diag}(1,i,i)$, transforms system~(\ref{localLinearSystemSemiDiscrete}) into $\tilde{\Psi}'=SMS^{-1}\tilde{\Psi}$, where $SMS^{-1}$ is a real matrix. Since $M$ and $SMS^{-1}$ are similar, the characteristic polynomial of $M$ has real coefficients, so that $M$ has at least one real eigenvalue, $\lambda_1=\mu_g$, and the other two are a pair of complex-conjugate eigenvalues, $\lambda_{2,3}=\mu\pm i\,\omega$ in all the cases considered. For the exact system, $\lambda_1=0$ and its eigenvector is the geostrophic equilibrium, which is stationary; for the numerical schemes, the numerical dissipation makes $\lambda_1=\mu_g$ negative in all the cases considered for Geos-NWB1, Geos-LWB1 and Geos-NWB2, and for Geos-LWB2 in the configuration of Figure~\ref{SemiDiscreteGraphs}, so that $-1/\mu_g$ is the e-folding time of the geostrophic mode, whereas $\lambda_{2,3}$ correspond to the inertia–gravity waves.}
To visualize the results shown in Figures~\ref{SemiDiscreteGraphs} and~\ref{explicitRK}, we construct one-dimensional slices of the dispersion and amplification diagrams along specific directions within the first quadrant of $\mathbb{R}^2$. It is important to observe that the matrices $M=M_1+M_2$ for both first- and second-order schemes~(\ref{sm:matrices}) include terms of the form $\sin(k_1 R\Delta)$, $\sin(k_2 R\Delta)$, $\cos(k_1 R\Delta)$, $\cos(k_2 R\Delta)$, $\sin(2k_1 R\Delta)$, $\cos(2k_1 R\Delta)$, $\sin(2 k_2 R\Delta)$ and $\cos(2 k_2 R\Delta)$, where $\Delta = \Delta \theta=\Delta\varphi$. The amplification of these trigonometric terms reaches a maximum within the domain:
\[
0 \leq k_1 R\Delta \leq \pi, \quad 0 \leq k_2 R\Delta \leq \pi,
\]
which implies that the total wavenumber $\|k\| = \sqrt{k_1^2 + k_2^2}$ satisfies:
\[
0 \leq \|k\| R\Delta \leq \sqrt{2}\pi,
\]
or, in normalized form:
\[
0 \leq \frac{\|k\| R\Delta}{\sqrt{2}\pi} \leq 1.
\]
Given a normalized scalar $\xi \in [0,1]$ and a unit vector $d = (d_1, d_2)$ indicating a direction in the first quadrant, we define the total wavenumber as $\|k\| = \frac{\sqrt{2}\pi \xi}{R \Delta}$. The corresponding components are then $k_1 = d_1 \|k\|$ and $k_2 = d_2 \|k\|$, so that $k = (k_1, k_2)$ points in the direction of $d$ and its norm is parameterized by $\xi$. For each such wavenumber vector $k$, we numerically compute the eigenvalues of $M$. The dispersion diagram then plots the normalized frequency $\frac{\omega}{f}$ against $\xi$, while the amplification diagram shows the wave amplification factor $e^{-\mu T_0}$, evaluated at the normalized time $T_0=\frac{R \Delta \sigma}{\sqrt{gH}}$, also as a function of $\xi$.

\section{Angular frequency for the explicit schemes} \label{sm:angularFrequExplicit}
Let:
\begin{equation} \label{localLinearMethod}
    \Psi^{n+1} = A \Psi^n,
\end{equation}
be an iterative method applied to the semi-discrete system~(\ref{localLinearSystemSemiDiscrete}), where $A$ is an iteration matrix that approximates the matrix exponential $e^{\Delta t M}$ (i.e., $A\approx e^{\Delta t M}$) and $\Psi^n \in \mathbb{C}^3$. Since $\lambda \in \text{sp}(M)$ implies $\alpha \approx e^{\Delta t \lambda} \in \text{sp}(A)$, and given that $M$ has three eigenvalues—one real and two complex conjugates—the same spectral structure holds for $A$. The matrix $A$ is defined as in Subsection~\ref{subsec:explicitSchemes}, and the discrete solution $\Psi^n$ takes the form~(\ref{localExplicitPlanarSolutions}), which is:
\[
\Psi^n = e^{i\omega t_n}e^{i(Rk_1\theta_i+Rk_2\varphi_i)}X^{n},
\]
where $X^n= (\Psi_h^n,\Psi_{\theta}^n,\Psi_{\varphi}^n)^{\mathrm{T}}$.
Substituting this expression into~(\ref{localLinearMethod}) yields:
\[
e^{i \omega (t_n + \Delta t)}e^{i(Rk_{1}\theta_i+Rk_{2}\varphi_i)}X^{n+1} =  e^{i \omega t_n}e^{i(Rk_{1}\theta_i+Rk_{2}\varphi_i)}AX^n,
\]
which simplifies to:
\[
X^{n+1}=e^{-i\omega\Delta t}AX^n.
\]
Assuming $A$ is diagonalizable, we can write it as $A=R\Lambda R^{-1}$, where $R$ is the matrix whose columns are eigenvectors and $\Lambda=\text{diag}(\alpha_0,\alpha_1,\alpha_2)$ contains the eigenvalues. Then, the previous equation becomes:
\[
R^{-1}X^{n+1}=e^{-i\omega \Delta t}\Lambda R^{-1}X^n.
\]
Defining $Y^n:=R^{-1}X^n$, we obtain a decoupled system:
\[
Y^{n+1}=e^{-i\omega \Delta t}\Lambda Y^n.
\]
For the $l$-th component corresponding to a complex eigenvalue $\alpha_l$, we have:
\[
y_l^{n+1}=e^{-i\omega \Delta t} \alpha_l y_l^n=e^{-i\omega \Delta t} |\alpha_l|e^{i \arg(\alpha_l)}y_l^n=|\alpha_l|y_l^ne^{i(\arg(\alpha_l)-\omega\Delta t)}.
\]
In order to ensure that $Y^{n+1}\in\mathbb{R}^3$, the phase of the eigenvalues must satisfy:
\[
\arg(\alpha_l)=\omega \Delta t, \quad \text{or equivalently}, \quad \omega=\frac{\arg(\alpha_l)}{\Delta t}.
\]

\section{Damping of the geostrophic mode for the fully discrete schemes} \label{sm:geoExplicit}
\begin{figure}[htbp]
    \centering
    \includegraphics[width=\textwidth]{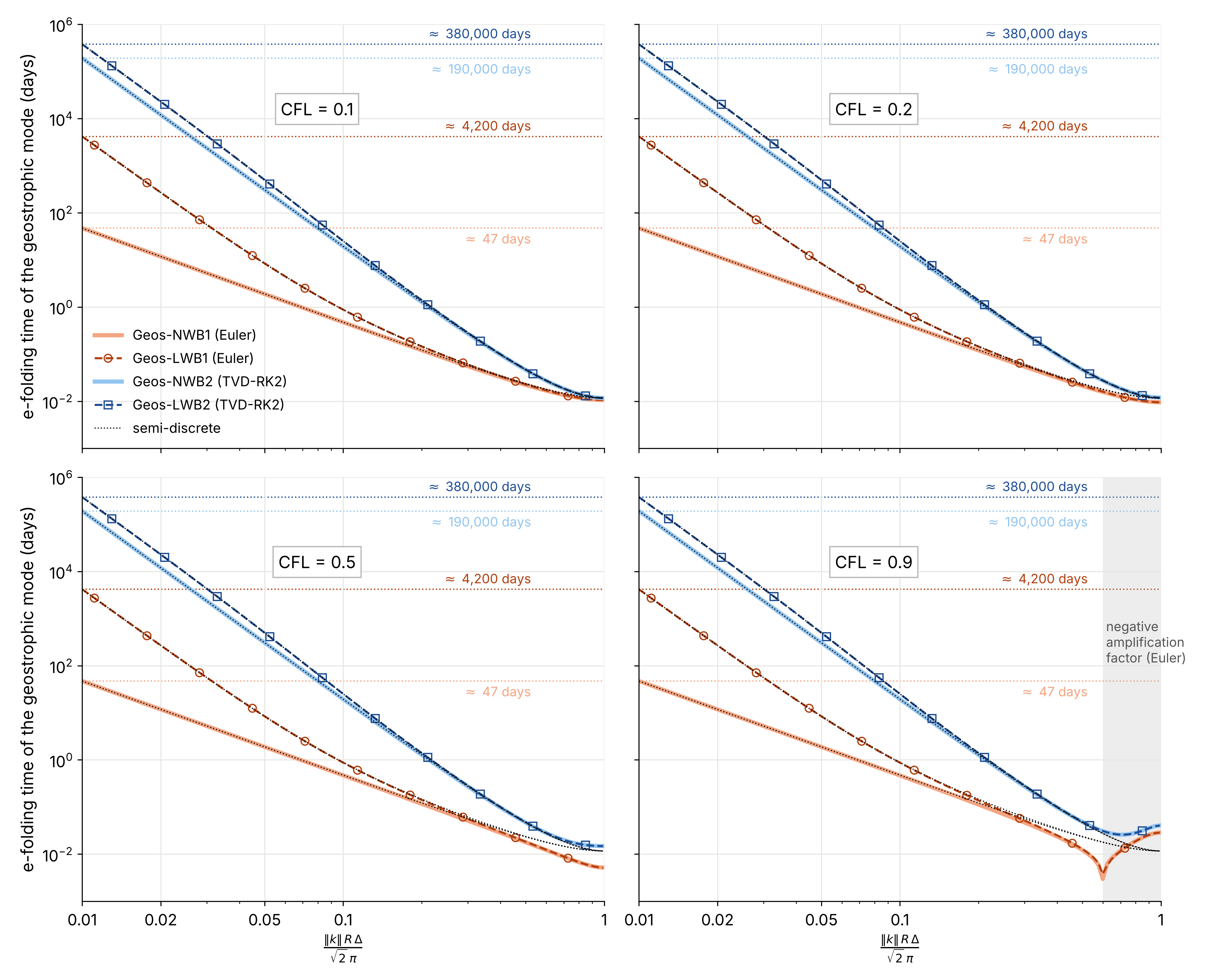}
    \caption{e-folding time $\tau=-\Delta t/\log|\alpha_g|$ (in days) of the geostrophic mode for the fully discrete schemes, first-order schemes with the forward Euler integrator and second-order schemes with the second-order TVD Runge--Kutta integrator, for several CFL values, at $\varphi_0=45^{\circ}$, direction $d=(\frac{1}{\sqrt{2}},\frac{1}{\sqrt{2}})$, and $R_d=2R\Delta$. The dotted black lines show the e-folding times $-1/\mu_g$ of the corresponding semi-discrete schemes (Figure~\ref{GeostrophicMode}a). The shaded region indicates the wavenumbers for which the amplification factor $\alpha_g$ of the first-order schemes with the Euler integrator is negative.\label{fig:smGeoExplicit}}
\end{figure}

{The analysis of the geostrophic mode carried out in Section~\ref{sec:5_semiDiscreteDiagrams} for the semi-discrete schemes can be extended to the fully discrete schemes of Section~\ref{subsec:explicitSchemes}. Since the iteration matrix $A$ is a polynomial in $\Delta t M$ (namely $A=I+\Delta t M$ for the forward Euler integrator and $A=\frac{1}{2}\big(I+(I+\Delta t M)^2\big)$ for the second-order TVD Runge--Kutta integrator), it shares the eigenvectors of $M$, and the eigenvalue of $A$ associated with the geostrophic mode is $\alpha_g=1+\Delta t\,\mu_g$ (Euler) or $\alpha_g=1+\Delta t\,\mu_g+\frac{1}{2}(\Delta t\,\mu_g)^2$ (Runge--Kutta). Both are real, so that the geostrophic mode does not propagate, and its amplitude is multiplied by $|\alpha_g|$ at each time step. The corresponding e-folding time is $\tau=-\Delta t/\log|\alpha_g|$, which reduces to $-1/\mu_g$ as $\Delta t\,\mu_g\to 0$.

Figure~\ref{fig:smGeoExplicit} compares the e-folding times of the fully discrete schemes with those of the semi-discrete ones for the same CFL values as in Figure~\ref{explicitRK}, under the assumptions of Figure~\ref{GeostrophicMode}a. For the long waves, where the geostrophic mode is preserved over long times, the curves are indistinguishable: for $\frac{\|k\|R\Delta}{\sqrt{2}\pi}\leq 0.2$ and $\mathrm{CFL}\leq 0.9$, the relative differences between the e-folding times of the fully discrete and semi-discrete schemes are below $3\times10^{-5}$ for the second-order schemes and below $8\%$ for the first-order ones. Therefore, the conclusions drawn from Figure~\ref{GeostrophicMode} also hold for the fully discrete schemes: the linearly well-balanced reconstructions increase the e-folding time of the geostrophic mode by more than one order of magnitude for the first-order schemes at long wavelengths, and by a factor close to two for the second-order ones. Larger differences only appear for shorter waves, which are damped within a few hours by all schemes. In particular, for $\mathrm{CFL}=0.9$ and $\frac{\|k\|R\Delta}{\sqrt{2}\pi} \gtrsim 0.6$, the Euler integrator yields negative values of $\alpha_g$ (i.e., $\Delta t\,\mu_g<-1$) for the first-order schemes, so that these modes change sign at each time step while being damped.}

\section{Essentials of non-harmonic wave theory} \label{sm:nonHarmonics}
The key idea of this non-harmonic theory is to seek zonally propagating solutions of~(\ref{2DLinearRtotatingSWESphereDefinitive}) whose amplitude varies only with latitude. In other words, we impose solutions of the form~(\ref{SemiArmonicosWaves}), obtaining the following eigenvalue system:
\begin{equation} \label{eigenvalueSystem}
\left( \begin{array}{ccc}
    0 & 2\Omega \sin \varphi & \frac{g}{R\cos \varphi} \\[1.5ex]
    \frac{2\Omega \sin\varphi}{k^2} & 0 & \frac{g}{Rk^2} \frac{d}{d \varphi} \\[1.5ex]
    \frac{H}{R \cos\varphi} & \frac{H}{R} \left( \tan \varphi - \frac{d}{d\varphi} \right) & 0 \\
\end{array} \right) \left( \begin{array}{c} \widetilde{u_{\theta}} \\[1.5ex] \widetilde{V} \\[1.5ex] \widetilde{h} \end{array} \right) = C \left( \begin{array}{c} \widetilde{u_{\theta}} \\[1.5ex] \widetilde{V} \\[1.5ex] \widetilde{h} \end{array} \right),
\end{equation}
where the latitude-dependent functions are the eigenfunctions, and the phase speed takes the role of the eigenvalue. Algebraic manipulation of these equations leads to the time-independent Schrödinger-like equation~(\ref{schrodingerEquation}):
\[
\alpha \frac{d^2 \psi}{d \varphi^2} + \left[ E - U(\varphi) \right] \psi = 0,
\]
where $\alpha=\frac{gH}{(2\Omega R)^2}$ is a dimensionless parameter that controls the regime (baroclinic or barotropic) these waves lie on, and $E=k^2 C^2 - \frac{\alpha}{C}$ is the energy level.

Depending on the type of waves being studied, the expression of the potential $U$ in equation~(\ref{schrodingerEquation}) is treated differently to avoid possible singularities. For Rossby waves, it is expressed as $U(\varphi)=U_1(\varphi)+\alpha U_2(\varphi)$, where:
{\small
\[
U_1(\varphi)=\sin^2\varphi+\frac{\alpha k^2}{\cos^2\varphi},
\]
\[
U_2(\varphi)= \frac{3}{4}\tan^2\varphi \left(\frac{\alpha+C^2 \cos^2\varphi}{\alpha-C^2 \cos^2\varphi} \right)^2-\frac{1}{2}\left(\frac{\alpha+C^2 \cos^2\varphi}{\alpha-C^2 \cos^2\varphi} \right)-\tan^2\varphi \left(\frac{\alpha+2C^2 \cos^2\varphi}{\alpha-C^2 \cos^2\varphi} \right),
\]
}
and we have the relation
\[
\psi(\varphi)=\widetilde{V}(\varphi) \cos \varphi \sqrt{\frac{C \cos\varphi}{\alpha-C^2 \cos^2\varphi}},
\]
which establishes the connection between solutions to the Schrödinger-like equation~(\ref{schrodingerEquation}) and the eigenfunction $\widetilde{V}$. In planar theory, the phase speed of Rossby waves is smaller (in absolute value) than the speed of gravity waves~\cite{Pedlosky1987}; in the spherical domain, this bound translates to $C^2<\alpha$, thus avoiding singularities in the denominator of the above expressions.

On the other hand, for Poincaré waves, an alternative expression is needed, as these denominators may vanish at latitudes in the range $-\pi/2\leq \varphi \leq \pi/2$ where $\cos\varphi=\frac{\alpha^{1/2}}{C}$. To obtain it, a different manipulation of~(\ref{eigenvalueSystem}) is performed, leading to a different potential $U(\varphi)=U_1(\varphi)+\alpha W_2(\varphi)$, where:
\[
W_2(\varphi) = -\frac{1}{4}\tan^2\varphi-\frac{1}{2}+\frac{3\sin^2\varphi \cos^2\varphi}{(\omega^2-\sin^2\varphi)^2}+\frac{1-3\sin^2\varphi}{\omega^2-\sin^2\varphi}-\frac{2}{C}\left(\frac{\omega^2}{\omega^2-\sin^2\varphi} \right),
\]
and the relation between solutions to~(\ref{schrodingerEquation}) and the eigenfunction $\widetilde{h}$ is given by:
\[
\psi(\varphi)=\widetilde{h}(\varphi) \sqrt{\frac{\alpha C \cos\varphi}{\omega^2 - \sin^2\varphi}}.
\]
In this case, it is guaranteed that $\omega^2>1$ (provided $k>1$) for Poincaré waves, avoiding singularities in the denominator.

Based on the theoretical considerations and the numerical experiments reported by the authors in~\cite{Paldor2013}, it is established that the terms $\alpha U_2(\varphi)$ and $\alpha W_2(\varphi)$ can be safely neglected, the resulting errors decreasing as $k$ or $n$ increase. For the barotropic value $\alpha=0.05$ considered in this work, however, the approximate phase speeds may differ significantly from the exact ones for small $n$ and $k$ (see Figure~5 and Section~6.1.2), 
so that the exact dispersion relation is used as reference in Section~6. Consequently, for the purpose of deriving analytical solutions, the potential in both cases is reduced to $U(\varphi)=U_1(\varphi)$ in equation~(\ref{schrodingerEquation}). Introducing the change of variable $\mu=\sin \varphi$, this equation is recast in the form:
\begin{equation} \label{schrodingerEquationTransformed}
\alpha(1-\mu^2)\frac{d^2 \phi}{d\mu^2}-\alpha\mu\frac{d\phi}{d\mu}+\left[E-\left(\mu^2+\frac{\alpha k^2}{1-\mu^2}\right)\right]\phi=0.
\end{equation}
As demonstrated in~\cite{Paldor2013, Shamir2016}, equation~(\ref{schrodingerEquationTransformed}), and therefore equation~(\ref{schrodingerEquation}), admits analytical solutions given by expression~(\ref{eigenFunctions}).

\bibliographystyle{siamplain}
\bibliography{qhysea_v0}

\begin{thebibliography}{10}

\bibitem{ARAKAWA1977}
{\sc A.~Arakawa and V.~R. Lamb}, {\em Computational design of the basic
  dynamical processes of the {UCLA} general circulation model}, Elsevier, 1977,
  pp.~173--265, \url{https://doi.org/10.1016/b978-0-12-460817-7.50009-4}.

\bibitem{Arpaia2022}
{\sc L.~Arpaia, M.~Ricchiuto, A.~G. Filippini, and R.~Pedreros}, {\em An
  efficient covariant frame for the spherical shallow water equations: well
  balanced {DG} approximation and application to tsunami and storm surge},
  Ocean Modelling, 169 (2022), p.~101915,
  \url{https://doi.org/10.1016/j.ocemod.2021.101915}.

\bibitem{Audusse2018}
{\sc E.~Audusse, M.~H. Do, P.~Omnes, and Y.~Penel}, {\em Analysis of modified
  {G}odunov type schemes for the two-dimensional linear wave equation with
  {C}oriolis source term on cartesian meshes}, Journal of Computational
  Physics, 373 (2018), pp.~91--129,
  \url{https://doi.org/10.1016/j.jcp.2018.05.015}.

\bibitem{Audusse2021}
{\sc E.~Audusse, V.~Dubos, A.~Duran, N.~Gaveau, Y.~Nasseri, and Y.~Penel}, {\em
  Numerical approximation of the shallow water equations with {C}oriolis source
  term}, ESAIM: Proceedings and Surveys, 70 (2021), pp.~31--44,
  \url{https://doi.org/10.1051/proc/202107003}.

\bibitem{Audusse2011}
{\sc E.~Audusse, R.~Klein, D.~D. Nguyen, and S.~Vater}, {\em Preservation of
  the discrete geostrophic equilibrium in shallow water flows}, Springer Berlin
  Heidelberg, 2011, pp.~59--67,
  \url{https://doi.org/10.1007/978-3-642-20671-9\_7}.

\bibitem{Bernard2009}
{\sc P.-E. Bernard, J.-F. Remacle, R.~Comblen, V.~Legat, and K.~Hillewaert},
  {\em High-order discontinuous {G}alerkin schemes on general {2D} manifolds
  applied to the shallow water equations}, Journal of Computational Physics,
  228 (2009), pp.~6514--6535, \url{https://doi.org/10.1016/j.jcp.2009.05.046}.

\bibitem{Bonev2018}
{\sc B.~Bonev, J.~S. Hesthaven, F.~X. Giraldo, and M.~A. Kopera}, {\em
  Discontinuous {G}alerkin scheme for the spherical shallow water equations
  with applications to tsunami modeling and prediction}, Journal of
  Computational Physics, 362 (2018), pp.~425--448,
  \url{https://doi.org/10.1016/j.jcp.2018.02.008}.

\bibitem{BOUCHUT2004}
{\sc F.~Bouchut, J.~L. Sommer, and V.~Zeitlin}, {\em Frontal geostrophic
  adjustment and nonlinear wave phenomena in one-dimensional rotating shallow
  water. {P}art 2. {H}igh-resolution numerical simulations}, Journal of Fluid
  Mechanics, 514 (2004), pp.~35--63,
  \url{https://doi.org/10.1017/s0022112004009991}.

\bibitem{Cahn1945}
{\sc A.~Cahn}, {\em An investigation of the free oscillations of a simple
  current system}, Journal of Meteorology, 2 (1945), pp.~113--119.

\bibitem{Castro2008a}
{\sc M.~Castro, J.~M. Gallardo, J.~A. López-García, and C.~Parés}, {\em
  Well-balanced high order extensions of {G}odunov’s method for semilinear
  balance laws}, SIAM Journal on Numerical Analysis, 46 (2008), pp.~1012--1039,
  \url{https://doi.org/10.1137/060674879}.

\bibitem{Castro2013}
{\sc M.~J. Castro, J.~M. Gallardo, and A.~Marquina}, {\em A class of incomplete
  {R}iemann solvers based on uniform rational approximations to the absolute
  value function}, Journal of Scientific Computing, 60 (2013), pp.~363--389,
  \url{https://doi.org/10.1007/s10915-013-9800-2}.

\bibitem{Castro2008}
{\sc M.~J. Castro, J.~A. López, and C.~Parés}, {\em Finite volume simulation
  of the geostrophic adjustment in a rotating shallow water system}, SIAM
  Journal on Scientific Computing, 31 (2008), pp.~444--477,
  \url{https://doi.org/10.1137/070707166}.

\bibitem{Castro2017}
{\sc M.~J. Castro, S.~Ortega, and C.~Parés}, {\em Well-balanced methods for
  the shallow water equations in spherical coordinates}, Computers and Fluids,
  157 (2017), pp.~196--207,
  \url{https://doi.org/10.1016/j.compfluid.2017.08.035}.

\bibitem{Castro2009}
{\sc M.~J. Castro, A.~Pardo, C.~Parés, and E.~F. Toro}, {\em On some fast
  well-balanced first order solvers for nonconservative systems}, Mathematics
  of Computation, 79 (2009), pp.~1427--1472,
  \url{https://doi.org/10.1090/s0025-5718-09-02317-5}.

\bibitem{Castro2020}
{\sc M.~J. Castro and C.~Parés}, {\em Well-balanced high-order finite volume
  methods for systems of balance laws}, Journal of Scientific Computing, 82
  (2020), \url{https://doi.org/10.1007/s10915-020-01149-5}.

\bibitem{CastroDiaz2012}
{\sc M.~J. Castro~Díaz and E.~Fernández-Nieto}, {\em A class of
  computationally fast first order finite volume solvers: {PVM} methods}, SIAM
  Journal on Scientific Computing, 34 (2012), pp.~A2173--A2196,
  \url{https://doi.org/10.1137/100795280}.

\bibitem{CastroDiaz2018}
{\sc M.~J. Castro-Díaz and M.~Semplice}, {\em Third and fourth order
  well-balanced schemes for the shallow water equations based on the {CWENO}
  reconstruction}, International Journal for Numerical Methods in Fluids,
  (2018), \url{https://doi.org/10.48550/ARXIV.1807.10069}.

\bibitem{Chertock2017}
{\sc A.~Chertock, M.~Dudzinski, A.~Kurganov, and M.~Lukáčová-Medvid’ová},
  {\em Well-balanced schemes for the shallow water equations with {C}oriolis
  forces}, Numerische Mathematik, 138 (2017), pp.~939--973,
  \url{https://doi.org/10.1007/s00211-017-0928-0}.

\bibitem{Cravero2017}
{\sc I.~Cravero, G.~Puppo, M.~Semplice, and G.~Visconti}, {\em {CWENO}:
  uniformly accurate reconstructions for balance laws}, Mathematics of
  Computation, 87 (2017), pp.~1689--1719,
  \url{https://doi.org/10.1090/mcom/3273}.

\bibitem{Cravero2015}
{\sc I.~Cravero and M.~Semplice}, {\em On the accuracy of {WENO} and {CWENO}
  reconstructions of third order on nonuniform meshes}, Journal of Scientific
  Computing, 67 (2015), pp.~1219--1246,
  \url{https://doi.org/10.1007/s10915-015-0123-3}.

\bibitem{DeLeon2009}
{\sc Y.~De-Leon and N.~Paldor}, {\em Linear waves in midlatitudes on the
  rotating spherical {E}arth}, Journal of Physical Oceanography, 39 (2009),
  pp.~3204--3215, \url{https://doi.org/10.1175/2009jpo4083.1}.

\bibitem{DeLeon2011}
{\sc Y.~De-Leon and N.~Paldor}, {\em Zonally propagating wave solutions of
  {L}aplace tidal equations in a baroclinic ocean of an aqua-planet}, Tellus A:
  Dynamic Meteorology and Oceanography, 63 (2011), p.~348,
  \url{https://doi.org/10.1111/j.1600-0870.2010.00490.x}.

\bibitem{Denamiel2019a}
{\sc C.~Denamiel, J.~Šepić, X.~Huan, C.~Bolzer, and I.~Vilibić}, {\em
  Stochastic surrogate model for meteotsunami early warning system in the
  eastern {A}driatic {S}ea}, Journal of Geophysical Research: Oceans, 124
  (2019), pp.~8485--8499, \url{https://doi.org/10.1029/2019jc015574}.

\bibitem{Denamiel2019b}
{\sc C.~Denamiel, J.~Šepić, D.~Ivanković, and I.~Vilibić}, {\em The
  {A}driatic {S}ea and {C}oast modelling suite: evaluation of the meteotsunami
  forecast component}, Ocean Modelling, 135 (2019), pp.~71--93,
  \url{https://doi.org/10.1016/j.ocemod.2019.02.003}.

\bibitem{Desveaux2021}
{\sc V.~Desveaux and A.~Masset}, {\em A fully well-balanced scheme for shallow
  water equations with {C}oriolis force}, 2021,
  \url{https://doi.org/10.48550/ARXIV.2105.08357}.

\bibitem{Do2023}
{\sc M.-H. Do, V.-T. Nguyen, and P.~Omnes}, {\em Analysis of dissipation
  operators that damp spurious modes while maintaining discrete approximate
  geostrophic equilibriums for the {B}-grid staggered scheme on triangular
  meshes}, Journal of Computational Physics, 489 (2023), p.~112261,
  \url{https://doi.org/10.1016/j.jcp.2023.112261}.

\bibitem{Gallardo2008}
{\sc J.~M. Gallardo, M.~Castro, C.~Parés, and J.~M. González-Vida}, {\em On a
  well-balanced high-order finite volume scheme for the shallow water equations
  with bottom topography and dry areas}, Springer Berlin Heidelberg, 2008,
  pp.~259--270, \url{https://doi.org/10.1007/978-3-540-75712-2\_21}.

\bibitem{Gallardo2011}
{\sc J.~M. Gallardo, S.~Ortega, M.~de~la Asunción, and J.~M. Mantas}, {\em
  Two-dimensional compact third-order polynomial reconstructions. {S}olving
  nonconservative hyperbolic systems using {GPUs}}, Journal of Scientific
  Computing, 48 (2011), pp.~141--163,
  \url{https://doi.org/10.1007/s10915-011-9470-x}.

\bibitem{GarciaNavarro2019}
{\sc P.~García-Navarro, J.~Murillo, J.~Fernández-Pato, I.~Echeverribar, and
  M.~Morales-Hernández}, {\em The shallow water equations and their
  application to realistic cases}, Environmental Fluid Mechanics, 19 (2019),
  pp.~1235--1252, \url{https://doi.org/10.1007/s10652-018-09657-7}.

\bibitem{GonzalezPino2026}
{\sc A.~González, M.~J. Castro, and J.~Macías}, {\em Asymptotically
  well-balanced geostrophic reconstruction finite volume numerical schemes for
  the two-dimensional rotating {NLSWE} in spherical coordinates}, SIAM Journal
  on Applied Mathematics, 86 (2026), pp.~1974--2002,
  \url{https://doi.org/10.1137/25m1726522}.

\bibitem{GonzalezTabernero2024}
{\sc V.~González~Tabernero, M.~J. Castro, and J.~García-Rodríguez}, {\em
  High-order well-balanced numerical schemes for one-dimensional shallow-water
  systems with {C}oriolis terms}, Applied Mathematics and Computation, 469
  (2024), p.~128528, \url{https://doi.org/10.1016/j.amc.2023.128528}.

\bibitem{Gottlieb1998}
{\sc S.~Gottlieb and C.-W. Shu}, {\em Total variation diminishing
  {R}unge-{K}utta schemes}, Mathematics of Computation, 67 (1998), pp.~73--85,
  \url{https://doi.org/10.1090/s0025-5718-98-00913-2}.

\bibitem{GomezBueno2021}
{\sc I.~Gómez-Bueno, M.~J.~C. Díaz, C.~Parés, and G.~Russo}, {\em
  Collocation methods for high-order well-balanced methods for systems of
  balance laws}, Mathematics, 9 (2021), p.~1799,
  \url{https://doi.org/10.3390/math9151799}.

\bibitem{Harten1997}
{\sc A.~Harten, B.~Engquist, S.~Osher, and S.~R. Chakravarthy}, {\em Uniformly
  high order accurate essentially non-oscillatory schemes, {III}}, Journal of
  Computational Physics, 131 (1997), pp.~3--47,
  \url{https://doi.org/10.1006/jcph.1996.5632}.

\bibitem{Horvath2018}
{\sc K.~Horvath, J.~Šepić, and M.~T. Prtenjak}, {\em Atmospheric forcing
  conducive for the {A}driatic 25 {J}une 2014 meteotsunami event}, Pure and
  Applied Geophysics, 175 (2018), pp.~3817--3837,
  \url{https://doi.org/10.1007/s00024-018-1902-1}.

\bibitem{Kasahara1976}
{\sc A.~Kasahara}, {\em Normal modes of ultralong waves in the atmosphere},
  Monthly Weather Review, 104 (1976), pp.~669--690,
  \url{https://doi.org/10.1175/1520-0493(1976)104<0669:nmouwi>2.0.co;2}.

\bibitem{Kent2023}
{\sc J.~Kent, T.~Melvin, and G.~A. Wimmer}, {\em A mixed finite-element
  discretisation of the shallow-water equations}, Geoscientific Model
  Development, 16 (2023), pp.~1265--1276,
  \url{https://doi.org/10.5194/gmd-16-1265-2023}.

\bibitem{Kuo1997}
{\sc A.~C. Kuo and L.~M. Polvani}, {\em Time-dependent fully nonlinear
  geostrophic adjustment}, Journal of Physical Oceanography, 27 (1997),
  pp.~1614--1634, \url{https://doi.org/https://doi.org/10.7916/D8GB2F4R}.

\bibitem{Kuo2000}
{\sc A.~C. Kuo and L.~M. Polvani}, {\em Nonlinear geostrophic adjustment,
  cyclone/anticyclone asymmetry, and potential vorticity rearrangement},
  Physics of Fluids, 12 (2000), pp.~1087--1100,
  \url{https://doi.org/10.1063/1.870363}.

\bibitem{LeRoux2005}
{\sc D.~Y. Le~Roux}, {\em Dispersion relation analysis of the
  ${P}_1^{NC}$--${P}_1$ finite-element pair in shallow-water models}, SIAM
  Journal on Scientific Computing, 27 (2005), pp.~394--414,
  \url{https://doi.org/10.1137/030602435}.

\bibitem{LeRoux2012}
{\sc D.~Y. Le~Roux}, {\em Spurious inertial oscillations in shallow-water
  models}, Journal of Computational Physics, 231 (2012), pp.~7959--7987,
  \url{https://doi.org/10.1016/j.jcp.2012.04.052}.

\bibitem{LeRoux2008}
{\sc D.~Y. Le~Roux and B.~Pouliot}, {\em Analysis of numerically induced
  oscillations in two-dimensional finite-element shallow-water models {P}art
  {II}: free planetary waves}, SIAM Journal on Scientific Computing, 30 (2008),
  pp.~1971--1991, \url{https://doi.org/10.1137/070697872}.

\bibitem{LeRoux2007}
{\sc D.~Y. Le~Roux, V.~Rostand, and B.~Pouliot}, {\em Analysis of numerically
  induced oscillations in {2D} finite-element shallow-water models {P}art {I}:
  inertia-gravity waves}, SIAM Journal on Scientific Computing, 29 (2007),
  pp.~331--360, \url{https://doi.org/10.1137/060650106}.

\bibitem{LonguetHiggins1968}
{\sc M.~S. Longuet-Higgins}, {\em The eigenfunctions of {L}aplace’s tidal
  equations over a sphere}, Philosophical Transactions of the Royal Society A:
  Mathematical, Physical and Engineering Sciences, 262 (1968), pp.~511--607,
  \url{https://doi.org/10.1098/rsta.1968.0003}.

\bibitem{LukacovaMedvid’ova2007}
{\sc M.~Lukáčová-Medvid’ová, S.~Noelle, and M.~Kraft}, {\em Well-balanced
  finite volume evolution {G}alerkin methods for the shallow water equations},
  Journal of Computational Physics, 221 (2007), pp.~122--147,
  \url{https://doi.org/10.1016/j.jcp.2006.06.015}.

\bibitem{Majda2012}
{\sc A.~Majda}, {\em Introduction to {PDEs} and Waves for the Atmosphere and
  Ocean}, AMS ebook collection, Courant Institute of Mathematical Sciences, New
  York, 2012.
\newblock Includes bibliographical references (p. 233-234). - Electronic
  reproduction; Providence, Rhode Island; American Mathematical Society; 2012.
  - Description based on print version record.

\bibitem{Melvin2018}
{\sc T.~Melvin}, {\em Dispersion analysis of the ${P}_{n}$--${P}_{n-1}^{DG}$
  mixed finite element pair for atmospheric modelling}, Journal of
  Computational Physics, 355 (2018), pp.~342--365,
  \url{https://doi.org/10.1016/j.jcp.2017.11.019}.

\bibitem{Melvin2024}
{\sc T.~Melvin, B.~Shipway, N.~Wood, T.~Benacchio, T.~Bendall, I.~Boutle,
  A.~Brown, C.~Johnson, J.~Kent, S.~Pring, C.~Smith, M.~Zerroukat, C.~Cotter,
  and J.~Thuburn}, {\em A mixed finite-element, finite-volume, semi-implicit
  discretisation for atmospheric dynamics: spherical geometry}, Quarterly
  Journal of the Royal Meteorological Society, 150 (2024), pp.~4252--4269,
  \url{https://doi.org/10.1002/qj.4814}.

\bibitem{Melvin2013}
{\sc T.~Melvin, A.~Staniforth, and C.~Cotter}, {\em A two-dimensional mixed
  finite-element pair on rectangles}, Quarterly Journal of the Royal
  Meteorological Society, 140 (2013), pp.~930--942,
  \url{https://doi.org/10.1002/qj.2189}.

\bibitem{Moura1976}
{\sc A.~D. Moura}, {\em The eigensolutions of the linearized balance equations
  over a sphere}, Journal of the Atmospheric Sciences, 33 (1976), pp.~877--907.

\bibitem{NavasMontilla2018}
{\sc A.~Navas-Montilla and J.~Murillo}, {\em {2D} well-balanced augmented
  {ADER} schemes for the shallow water equations with bed elevation and
  extension to the rotating frame}, Journal of Computational Physics, 372
  (2018), pp.~316--348, \url{https://doi.org/10.1016/j.jcp.2018.06.039}.

\bibitem{Paldor2013}
{\sc N.~Paldor, Y.~De-Leon, and O.~Shamir}, {\em Planetary ({R}ossby) waves and
  inertia--gravity ({P}oincaré) waves in a barotropic ocean over a sphere},
  Journal of Fluid Mechanics, 726 (2013), pp.~123--136,
  \url{https://doi.org/10.1017/jfm.2013.219}.

\bibitem{Paldor2006}
{\sc N.~Paldor and Y.~Dvorkin}, {\em Barotropic instability of a zonal jet:
  from nondivergent perturbations on the beta-plane to divergent perturbations
  on a sphere}, Journal of Physical Oceanography, 36 (2006), pp.~2271--2282,
  \url{https://doi.org/10.1175/jpo2960.1}.

\bibitem{Pedlosky1987}
{\sc J.~Pedlosky}, {\em Geophysical Fluid Dynamics}, Springer New York, 1987,
  \url{https://doi.org/10.1007/978-1-4612-4650-3}.

\bibitem{Rossby1938}
{\sc C.-G. Rossby}, {\em On the mutual adjustment of pressure and velocity
  distributions in certain simple current systems, {II}}, Journal of Marine
  Research, 1 (1938), pp.~239--263.

\bibitem{Serna2005}
{\sc S.~Serna and J.~Qian}, {\em Fifth-order weighted power-{ENO} schemes for
  {H}amilton-{J}acobi equations}, Journal of Scientific Computing, 29 (2005),
  pp.~57--81, \url{https://doi.org/10.1007/s10915-005-9015-2}.

\bibitem{Shamir2016}
{\sc O.~Shamir and N.~Paldor}, {\em A quantitative test case for global-scale
  dynamical cores based on analytic wave solutions of the shallow-water
  equations}, Quarterly Journal of the Royal Meteorological Society, 142
  (2016), pp.~2705--2714, \url{https://doi.org/10.1002/qj.2861}.

\bibitem{Skamarock2005}
{\sc W.~Skamarock, J.~Klemp, J.~Dudhia, D.~Gill, D.~Barker, and W.~Wang}, {\em
  A description of the advanced research {WRF} version 2}, tech. report,
  UCAR/NCAR, 2005, \url{https://doi.org/10.5065/D6DZ069T}.

\bibitem{Staniforth2013}
{\sc A.~Staniforth, T.~Melvin, and C.~Cotter}, {\em Analysis of a mixed
  finite-element pair proposed for an atmospheric dynamical core}, Quarterly
  Journal of the Royal Meteorological Society, 139 (2013), pp.~1239--1254,
  \url{https://doi.org/10.1002/qj.2028}.

\bibitem{Tort2014}
{\sc M.~Tort, T.~Dubos, F.~Bouchut, and V.~Zeitlin}, {\em Consistent
  shallow-water equations on the rotating sphere with complete {C}oriolis force
  and topography}, Journal of Fluid Mechanics, 748 (2014), pp.~789--821,
  \url{https://doi.org/10.1017/jfm.2014.172}.

\bibitem{Trefethen2000}
{\sc L.~N. Trefethen}, {\em Spectral Methods in {MATLAB}}, no.~10 in Software,
  Environments, Tools, Society for Industrial and Applied Mathematics,
  Philadelphia, PA, 2000.

\bibitem{Vallis2017}
{\sc G.~K. Vallis}, {\em Atmospheric and Oceanic Fluid Dynamics}, Cambridge
  University Press, Cambridge, second edition~ed., 2017.

\bibitem{Leer1979}
{\sc B.~van Leer}, {\em Towards the ultimate conservative difference scheme.
  {V}. {A} second-order sequel to {G}odunov’s method}, Journal of
  Computational Physics, 32 (1979), pp.~101--136,
  \url{https://doi.org/10.1016/0021-9991(79)90145-1}.

\bibitem{Winninghoff1968}
{\sc F.~J. Winninghoff}, {\em On the Adjustment Toward a Geostrophic Balance in
  a Simple Primitive Equation Model with Application to the Problems of
  Initialization and Objective Analysis}, PhD thesis, Department of
  Meteorology, University of California, Los Angeles, 1968.

\bibitem{Zagar2015}
{\sc N.~{\v{Z}}agar, A.~Kasahara, K.~Terasaki, J.~Tribbia, and H.~Tanaka}, {\em
  Normal-mode function representation of global {3-D} data sets: open-access
  software for the atmospheric research community}, Geoscientific Model
  Development, 8 (2015), pp.~1169--1195,
  \url{https://doi.org/10.5194/gmd-8-1169-2015}.

\bibitem{Zeitlin2018}
{\sc V.~Zeitlin}, {\em Geophysical Fluid Dynamics}, Oxford University Press,
  Oxford, United Kingdom, first edition~ed., 2018.

\bibitem{Sepic2016}
{\sc J.~Šepić, I.~Međugorac, I.~Janeković, N.~Dunić, and I.~Vilibić},
  {\em Multi-meteotsunami event in the {A}driatic {S}ea generated by
  atmospheric disturbances of 25--26 {J}une 2014}, Pure and Applied Geophysics,
  173 (2016), pp.~4117--4138, \url{https://doi.org/10.1007/s00024-016-1249-4}.

\bibitem{Sepic2015}
{\sc J.~Šepić, I.~Vilibić, A.~B. Rabinovich, and S.~Monserrat}, {\em
  Widespread tsunami-like waves of 23--27 {J}une in the {M}editerranean and
  {B}lack {S}eas generated by high-altitude atmospheric forcing}, Scientific
  Reports, 5 (2015), p.~11682, \url{https://doi.org/10.1038/srep11682}.

\end{thebibliography}
\end{document}